\documentclass[leqno,11pt]{article}%
\usepackage{amsfonts}
\usepackage{amsmath}
\usepackage{amssymb}
\usepackage[T1]{fontenc}
\usepackage{palatino}
\usepackage[colorlinks]{hyperref}
\usepackage{graphicx}%
\providecommand{\U}[1]{\protect\rule{.1in}{.1in}}
\hypersetup{colorlinks=true, urlcolor=red, linkcolor=blue, citecolor=blue}
\newtheorem{theorem}{Theorem}[section]

\newtheorem{condition}[theorem]{Condition}

\newtheorem{corollary}[theorem]{Corollary}

\newtheorem{definition}{Definition}[section]

\newtheorem{lemma}{Lemma}[section]

\newtheorem{proposition}{Proposition}[section]
\newtheorem{remark}{Remark}[section]

\newenvironment{proof}[1][Proof]{\noindent\textbf{#1.} }{\ \rule{0.5em}{0.5em}}
\begin{document}

\title{Viability for Backward Stochastic Differential Equations in Hilbert Spaces: A
Gaussian Characterization\thanks{E-mails:{\small aurika\_00@yahoo.com (Aureliu
Ionescu), eduard.rotenstein@uaic.ro (Eduard Rotenstein, corresponding
author)}}}
\author{Aureliu Ionescu$^{a}$, Eduard Rotenstein$^{a,b}$\medskip\\$^{a}${\small Simion Stoilow Institute of Mathematics of the Romanian Academy,
Bucharest, Romania}\\$^{b}${\small Faculty of Mathematics, "Alexandru Ioan Cuza" University, 9
Carol I Blvd., Ia\c{s}i,} {\small Romania}}
\maketitle

\begin{abstract}
We characterize the viability of a closed set $K$ for a backward stochastic
differential equation (BSDE), with values in a separable Hilbert space $H$,
driven by a cylindrical Wiener process, with a driver $f$ that is Lipschitz in
$(y,z)$. We prove that $K$ is viable if and only if $K$ is convex and there
exists $C\geq0$ such that
\[
2\left\langle y-\Pi_{K}y,f(t,y,z)\right\rangle \leq\Gamma_{K}(y,z)+C\,d_{K}%
^{2}(y),\quad\text{for all }t,y,z,
\]
where $\Gamma_{K}(y,z)$ is a \textit{Gaussian It\^{o} correction}: the lower
limit, as $h\searrow0$, of $h^{-1}(\mathbb{E}\,d_{K}^{2}(y+\sqrt{h}%
\,zg)-d_{K}^{2}(y))$, with $zg$ a Gaussian vector of covariance $zz^{\ast}$.
The condition is stated at every point and requires neither viscosity
solutions nor second-order differentiability of $d_{K}^{2}$. Necessity rests
on a distance contraction estimate and a short-time Gaussian expansion.
Sufficiency rests on a semigroup averaging inequality and on a time
discretization of the BSDE. We complement the main theorem with a first-order
sufficient condition, a boundary necessary condition through a Gaussian
curvature functional, and characterizations by boundary conditions alone for
convex sets with $C^{2}$ boundary and for the positive cone of $L^{2}$. As an
application, we characterize comparison for BSDEs in a Hilbert space ordered
by a closed convex cone and, more explicitly, for BSDEs with values in $L^{2}$
with possibly nonlocal drivers.

\end{abstract}

\textbf{Keywords and phrases: }backward stochastic differential equations in
Hilbert spaces, viability, cylindrical Wiener process, distance function,
comparison theorems

\textbf{MSC2020 Subject Classification: }60H10, 60H15, 49J53

\section{State of the art}

Hilbert-space valued BSDEs arise as adjoint equations in the control of SPDEs,
as described in Hu and Peng \cite{Hu/Peng:91}, Fuhrman, Hu and Tessitore
\cite{Fuhrman/Hu/Tessitore:13}, are used in infinite-dimensional control and
Kolmogorov equations (see Fuhrman and Tessitore \cite{Fuhrman/Tessitore:02}),
and as backward stochastic Riccati equations (see Guatteri and Tessitore
\cite{Guatteri/Tessitore:05}). Comparison theorems for backward SPDEs are
provided by Du, Qiu and Tang \cite{Du/Qiu/Tang:12}, \cite{Du/Tang:10} and they
are viability statements for the cone of nonnegative functions, for equations
with unbounded differential operators. On the forward side, stochastic
invariance for SPDEs has a substantial literature, see Buckdahn, Quincampoix
and Tessitore on $\varepsilon$-viability
\cite{Buckdahn/Quincampoix/Tessitore:08}, Goreac on quasi-tangency
\cite{Goreac:08}, Tappe on convex cones \cite{Tappe:19}, Marinelli and Scarpa
on positivity \cite{Marinelli/Scarpa:19}, and Da Prato and Frankowska
\cite{DaPrato/Frankowska:07}. Condition (c) of our Theorem \ref{thm:main} is
reminiscent of the stochastic quasi-tangency conditions of \cite{Goreac:08},
which also involve one-step Gaussian increments.

Let $H$ and $\Xi$ be two separable Hilbert spaces, $W$ a cylindrical Wiener
process on $\Xi$, and consider the backward stochastic differential equation
(for short, BSDE)
\begin{equation}
Y_{t}=\xi+\int_{t}^{T}f(s,Y_{s},Z_{s})\,ds-\int_{t}^{T}Z_{s}dW_{s},\qquad
t\in\lbrack0,T], \label{bsde}%
\end{equation}
with $Y$ taking values in $H$ and $Z$ in the space $L_{2}(\Xi,H)$ of
Hilbert--Schmidt operators. We say that a closed set $K\subset H$ is
\textit{viable} for (\ref{bsde}) if $Y_{t}\in K,$ for all $t,$ whenever the
terminal datum $\xi\in K$. We address the following question: \textit{which
conditions on the driver }$f$\textit{ characterize the viability of }%
$K$\textit{?}

Remark that, for $H=\mathbb{R}^{m}$ the answer is already given by Buckdahn,
Quincampoix and R\u{a}\c{s}canu \cite{Buckdahn/Quincampoix/Rascanu:00}. They
showed that a viable closed set is necessarily convex, and that viability is
characterized by a second-order condition imposed on $d_{K}^{2}$ at the points
where $d_{K}^{2}$ is twice differentiable. Their proof goes through viscosity
solutions for suitable PDEs. The main application is a comparison principle
for multidimensional BSDEs and for systems of semilinear parabolic PDEs. The
criterion was extended to BSDEs with jumps in Zhu \cite{Zhu:10}, and
first-order variants appear in the study of delta constraints by Chassagneux,
Elie and Kharroubi \cite{Chassagneux/Elie/Kharroubi:15}.

When we advance to the infinite dimensional setting, three tools of the
finite-dimensional theory disappear:\vspace{-0.1in}

\begin{enumerate}
\item The square of the distance function $d_{K}^{2}$ is only of class
$C^{1,1}$. There is no Rademacher or Alexandrov theorem in $H$, so a criterion
stated \textquotedblleft at the points where $d_{K}^{2}$ is twice
differentiable\textquotedblright\ carries no information in general.\vspace
{-0.1in}

\item The second-order behavior of $d_{K}^{2}$ is, in general, not a quadratic
form, already at some points in finite dimension. In finite dimension these
points are negligible, but in infinite dimension there is no such argument.
Hence the It\^{o} correction cannot be written as a trace, in general.\vspace
{-0.1in}

\item Second-order viscosity theory on $H$ requires additional structure, as
one can see in the discussion below.\vspace{-0.1in}
\end{enumerate}

Viability can also be seen through backward stochastic variational
inequalities. If the solution is forced by a reflection term to stay in $K$,
the BSDE features also a multivalued operator, which is of subdifferential
type, $\partial I_{K}.$ More precisely, it is the subdifferential operator of
the convexity indicator function of $K$. We refer, for example, to Pardoux and
R\u{a}\c{s}canu \cite{Pardoux/Rascanu:14} and to Maticiuc and R\u{a}\c{s}canu
\cite{Maticiuc/Rascanu:15} for such equations, which are intensively studied,
under various setups. When $K$ is viable and $\xi\in K$, the reflection is
never active: the solution $(Y,Z)$ of (\ref{bsde}) stays in $K$, so it solves
the stochastic variational inequality which appears, with zero reflection
term, since $0\in\partial I_{K}(Y_{t})$. Viability thus characterizes the
drivers for which the constraint $Y\in K$ costs nothing. This type of
equations is beyond the subject of the present research.

The article is organized as follows. Section \ref{sec:setting} fixes the
setting and the assumptions on the driver, recalls the tools from convex
analysis, and introduces, in Subsection
\ref{precise setup Gaussian Ito correction}, the Gaussian It\^{o} correction
$\Gamma_{K}$. Subsection \ref{sec:def} shows that viability forces convexity.
Section \ref{sec:main} contains the main result, Theorem \ref{thm:main}, which
characterizes viability through $\Gamma_{K}$. Necessity is proved in
Subsection \ref{sec:nec}, through a distance contraction estimate and a
short-time Gaussian expansion, and sufficiency in Subsection \ref{sec:suff},
through a Gaussian averaging lemma and a time discretization of the BSDE.
Section \ref{Some conditions} derives more tractable conditions: a first-order
sufficient condition (Subsection \ref{sec:A}), a necessary condition on the
boundary of $K$ involving the Gaussian curvature functional $\kappa_{K}$
(Subsection \ref{sec:B}), and, for convex sets with $C^{2}$ boundary, a
characterization by this boundary condition alone (Subsection \ref{sec:finite}%
). Section \ref{sets and app} applies these results to balls (Subsection
\ref{sec:ball}) and to the positive cone of $L^{2}$ (Subsection \ref{sec:cone}%
). It then derives comparison theorems for BSDEs in a Hilbert space ordered by
a closed convex cone (Subsection \ref{sec:comparison}), first for a general
cone and then, more explicitly, for BSDEs with values in $L^{2}$ with possibly
nonlocal drivers (Subsection \ref{sec:compL2}).

\subsection{Main result}

We replace the Hessian by a Gaussian object. For $y\in H$ and $z\in L_{2}%
(\Xi,H)$ let $zg$ be a centred Gaussian vector of $H$ with covariance
$zz^{\ast}$, and define%
\begin{equation}
Q_{h}(y,z):=\frac{\mathbb{E}\left[  d_{K}^{2}(y+\sqrt{h}\,zg)\right]
-d_{K}^{2}(y)}{h},\quad\text{and}\quad\Gamma_{K}(y,z)=\liminf_{h\searrow
0}Q_{h}(y,z). \label{QGdef}%
\end{equation}
More precisely, $z:\Xi\rightarrow H$ is a Hilbert-Schmidt operator, $z^{\ast
}:H\rightarrow\Xi$ is its adjoint, defined as $\left\langle z\xi
,v\right\rangle _{H}=\left\langle \xi,z^{\ast}v\right\rangle _{\Xi}.$ Then
$zz^{\ast}:H\rightarrow H$ is a positive self-adjoint operator, of trace
class, with $\operatorname{Tr}\left(  zz^{\ast}\right)  =\left\vert
z\right\vert _{L^{2}}^{2}.$ $zz^{\ast}$ is the covariance operator of the
Gaussian vector $zg=\sum_{k=1}^{\infty}g_{k}\,ze_{k}$, i.e. $\mathbb{E}\left[
\left\langle zg,a\right\rangle _{H}\left\langle zg,b\right\rangle _{H}\right]
=\left\langle zz^{\ast}a,b\right\rangle _{H},$ for all $a,b\in H$. The
detailed information on the space structure and instruments is introduced in
Section \ref{precise setup Gaussian Ito correction}. It is important to
mention here that in (\ref{QGdef}), only the pair of arguments $\left(
y,z\right)  $ appears in the formula of $Q_{h}$ since $g$, although it appears
on the right-hand side, is only the integration variable of the expectation.
The result does not depend on $g,$ but on its law, $\gamma,$ under which the
expectation will be considered (the rigorous setup is presented in Section
\ref{precise setup Gaussian Ito correction}):%
\[
Q_{h}(y,z):=\frac{\mathbb{E}\left[  d_{K}^{2}(y+\sqrt{h}\,zg)\right]
-d_{K}^{2}(y)}{h}=\frac{1}{h}%
%TCIMACRO{\dint _{\mathbb{R}^{\mathbb{N}}}}%
%BeginExpansion
{\displaystyle\int_{\mathbb{R}^{\mathbb{N}}}}
%EndExpansion
\left(  d_{K}^{2}(y+\sqrt{h}\,zx)-d_{K}^{2}\left(  y\right)  \right)
\gamma\left(  dx\right)  .
\]

Moreover, (\ref{QGdef}) is related to the heat semigroup, with covariance
$zz^{\ast}:$ for $s\geq0$,%
\[
\left(  P_{s}\varphi\right)  \left(  y\right)  :=\mathbb{E}\left[
\varphi\left(  y+\sqrt{s}\,zg\right)  \right]  ,\quad P_{0}\varphi=\varphi.
\]
The semigroup property is, in fact, the law equality given by
(\ref{law equality})-$\left(  i\right)  $. In the smooth case, the generator
is $\frac{1}{2}\operatorname{Tr}\left(  D^{2}\varphi zz^{\ast}\right)  ,$
which is exactly the It\^{o} correction. Then%
\[
Q_{h}(y,z):=\frac{\left(  P_{h}\varphi\right)  \left(  y\right)  -\left(
P_{0}\varphi\right)  \left(  y\right)  }{h}%
\]
is the difference quotient at time $0$ of $s\mapsto\left(  P_{s}%
\varphi\right)  \left(  y\right)  $, applied to $\varphi:=d_{K}^{2}$. It is
always well defined since the expectation is finite, $\varphi\left(  x\right)
\leq2\left\vert x\right\vert ^{2}+2d_{K}^{2}\left(  0\right)  $ and
$\mathbb{E}\left\vert zg\right\vert ^{2}=\left\vert z\right\vert ^{2}%
<+\infty.$ Moreover, it takes values in the interval $[0,|z|^{2}]$. Indeed,
$\varphi$ is convex, $\mathbb{E}\left[  zg\right]  =0$ and, according to
Jensen's inequality,%
\[
\mathbb{E}\left[  \varphi\left(  y+\sqrt{s}\,zg\right)  \right]  \geq
\varphi\left(  y+\sqrt{s}\mathbb{E}\left[  zg\right]  \right)  =\varphi\left(
y\right)  ,\quad\text{so}\quad Q_{h}\geq0.
\]
For the upper limit of the interval, according to Lemma \ref{lem:R}-$\left(
i\right)  $,%
\[
Q_{h}=\frac{1}{h}\mathbb{E}\left[  R\left(  y,y+\sqrt{h}\,zg\right)  \right]
\leq\frac{1}{h}\mathbb{E}\left[  \left\vert \sqrt{h}\,zg\right\vert
^{2}\right]  =\left\vert z\right\vert ^{2}.
\]

Let now $f$ be a deterministic driver, $L-$Lipschitz with respect to $(y,z)$
and continuous in $t,$ in the sense of Assumption (\ref{Assumptions on f}%
-$(\mathrm{D})$), presented in Section \ref{sec:setting}. We prove that a
closed set $K\subset H$ is viable if and only if $K$ is convex and there
exists $C\geq0$ such that
\[
2\left\langle y-\Pi_{K}y,f(t,y,z)\right\rangle \leq\Gamma_{K}(y,z)+Cd_{K}%
^{2}(y),\quad\text{for all }t\in\lbrack0,T],\ y\in H,\ z\in L_{2}(\Xi,H).
\]
Moreover, if $K$ is viable, the constant can be taken $C:=2L+L^{2}$. This is
the core of Theorem \ref{thm:main} and Proposition \ref{prop:convex}%
.$\smallskip$

If we compare to the finite dimensional setup, we see that in
\cite{Buckdahn/Quincampoix/Rascanu:00}, the second-order behavior of
$d_{K}^{2}$ is handled through viscosity solutions, that is, by touching
$d_{K}^{2}$ with smooth test functions, and the criterion is stated at the
points where $d_{K}^{2}$ is twice differentiable. In finite dimension such
points exist almost everywhere by Alexandrov's theorem. Our proof uses neither
viscosity solutions nor It\^{o}'s formula for $d_{K}^{2}$. Each ingredient of
the finite-dimensional argument has a substitute.$\smallskip$

\textit{Test functions are replaced by the Gaussian semigroup:} instead of
touching $d_{K}^{2}$ by a smooth function, we average it against a Gaussian
perturbation, through $Q_{h}$. Its lower limit $\Gamma_{K}$ plays the role of
the Hessian, or of a second-order jet. It is defined at every point and
requires no Alexandrov-type theorem.$\smallskip$

\textit{For the necessity condition:} Viability is equivalent to the
contraction estimate
\[
\mathbb{E}\left[  d_{K}^{2}(Y_{t})\right]  \leq e^{C(\tau-t)}\mathbb{E}\left[
d_{K}^{2}(\xi)\right]  ,
\]
for all terminal values $\xi$ (Lemma \ref{lem:contraction}). Testing it with
the Gaussian terminal value $\xi=y+z(W_{T}-W_{T-h})$ gives the condition at
every point $y$, including points far from $K$.$\smallskip$

\textit{For the sufficiency condition:} First, a semigroup argument with
Fatou's lemma shows that the pointwise condition implies a version uniform in
the scale $h$ (Lemma \ref{lem:averaging}). Second, a time discretization of
the BSDE, with conditional Jensen gaps on each step, propagates the estimate
(Section \ref{sec:suff}).$\smallskip$

A trace of the viscosity approach remains. Up to a change of constants,
condition $(c)$ of Theorem \ref{thm:main} can be written as
\[
d_{K}^{2}(y+h\,f(t,y,z))\leq(1+Ch)\mathbb{E}\left[  d_{K}^{2}(y+\sqrt
{h}\,zg)\right]  +o(h),
\]
which is a supersolution inequality for a one-step monotone scheme, in the
spirit of Barles and Souganidis \cite{Barles/Souganidis:91}, rather than for a
partial differential equation. This formulation is natural for BSDEs, and it
is what makes the infinite-dimensional case tractable. Second-order viscosity
theory on Hilbert spaces (see the monograph of Fabbri, Gozzi and
\'{S}wi\k{e}ch \cite{Fabbri/Gozzi/Swiech:17}) usually requires $B$-continuity
conditions and a special structure of the noise, because the trace term
$\mathrm{Tr}(D^{2}u\,\sigma\sigma^{\ast})$ is not defined for a merely bounded
$D^{2}u$ when $\sigma\sigma^{\ast}$ is not of trace class, as for a
cylindrical noise in $H$. In our setting $z$ is Hilbert--Schmidt, so
$zz^{\ast}$ is of trace class, but $d_{K}^{2}$ has no second derivative in
general. The Gaussian formulation needs neither $D^{2}d_{K}^{2}$ nor a test
function, and avoids these difficulties altogether.

\subsection{Further results}

We also obtain some important results regarding the following
issues:$\smallskip$

\textbf{First-order sufficiency} (Theorem \ref{thm:A}). If $\left\langle
y-\Pi_{K}y,f(t,y,z)\right\rangle \leq Cd_{K}^{2}(y)$, then $K$ is viable. For
drivers independent of $z$, viability is equivalent to $f(t,p)\in T_{K}(p)$
(Corollary \ref{cor:zindep}).$\smallskip$

\textbf{Boundary necessary condition} (Theorem \ref{thm:B}). $\left\langle
\nu,f(t,p,z)\right\rangle \leq\kappa_{K}(p,\nu,z)$ for every second-order
tangent $z$, with a Gaussian curvature functional $\kappa_{K}$. For $C^{2}$
boundaries, $\kappa_{K}=\tfrac{1}{2}\operatorname{Tr}(S_{p}zz^{\ast})$, with
$S_{p}$ the shape operator (Lemma \ref{lem:smoothkappa}).$\smallskip$

\textbf{Smooth convex sets} (Theorem \ref{thm:smooth}). If $\partial K$ is
$C^{2}$, viability is equivalent to the boundary condition $\left\langle
n(p),f(t,p,z)\right\rangle \leq\dfrac{1}{2}\operatorname{Tr}(S_{p}zz^{\ast}),$
for tangential $z$, with $S_{p}$ the shape operator. The constant does not
depend on the curvature, and no compactness is needed. The curvature is only
assumed to be bounded on bounded sets, which in infinite dimension is part of
the $C^{2}$ hypothesis, since bounded sets are not compact. For balls, the
condition is $\left\langle \nu_{p},f(t,p,z)\right\rangle \leq\dfrac{1}%
{2R}|z|^{2}$, and the whole Hilbert--Schmidt norm enters.$\smallskip$

\textbf{The positive cone of $L^{2}$} (Proposition \ref{prop:cone}). For
arbitrary Lipschitz drivers, viability is equivalent to $f(t,p,z)\geq0$ on
$\{p=0\},$ whenever $z=0$ on $\{p=0\}$. For local drivers this reduces to
$F(t,x,0,0)\geq0$.$\smallskip$

\textbf{Comparison theorems} (Section \ref{sec:comparison}). For an order on
$H$ given by a closed convex cone $C$, comparison is characterized by a
condition on the differences, involving $\Pi_{C}$ and $\Gamma_{C}$ (Theorem
\ref{thm:compgeneral}). For $C=L_{+}^{2}$ and two Lipschitz drivers on
$L^{2}(\Theta,\mu)$, possibly nonlocal (Theorem \ref{thm:comparison}),
comparison holds if and only if $f^{1}(t,y^{1},z^{1})\geq f^{2}(t,y^{2}%
,z^{2})$ on the coincidence set $\{y^{1}=y^{2}\}$, whenever $y^{1}\geq y^{2}$
and $z^{1}=z^{2}$ on that set. For local drivers this is $F_{1}\geq F_{2}$.

\section{Setting the problem\label{sec:setting}}

Let $H$ and $\Xi$ be real separable Hilbert spaces, $(e_{k})_{k\geq1}$ an
orthonormal basis of $\Xi$, $W$ a cylindrical Wiener process on $\Xi,$ defined
on a complete probability space $(\Omega,\mathcal{F},\mathbb{P})$, and
$(\mathcal{F}_{t})_{t}$ is its completed natural filtration. The space
$L_{2}(\Xi,H)$ denotes the Hilbert--Schmidt operators, with the norm $|z|$.
For $\nu\in H$ and $z\in L_{2}(\Xi,H)$, we write $z^{\ast}\nu\in\Xi$, so that
\[
|z^{\ast}\nu|^{2}=\sum_{k\geq1}\langle\nu,ze_{k}\rangle^{2},
\]
and, for $|\nu|=1$, $P_{\nu}=I-\nu\otimes\nu$. Then $|z|^{2}=|z^{\ast}\nu
|^{2}+|P_{\nu}z|^{2}$.$\smallskip$

For the driver of the BSDE (\ref{bsde}) we use one of the following two
frameworks, with a Lipschitz constant $L\geq0:$%
\begin{equation}
\left\{
\begin{array}
[c]{rl}%
(\mathrm{A}): & f:\Omega\times\lbrack0,T]\times H\times L_{2}(\Xi
,H)\rightarrow H\text{ is progressively measurable,}\medskip\\
& \mathbb{E}\left[
%TCIMACRO{\dint _{0}^{T}}%
%BeginExpansion
{\displaystyle\int_{0}^{T}}
%EndExpansion
\left\vert f(t,0,0)\right\vert ^{2}dt\right]  <\infty\quad\text{and}%
\quad\left\vert f(t,y,z)-f(t,y^{\prime},z^{\prime})\right\vert \leq L\left(
\left\vert y-y^{\prime}\right\vert +\left\vert z-z^{\prime}\right\vert
\right)  .\medskip\\
(\mathrm{D}): & f:[0,T]\times H\times L_{2}(\Xi,H)\rightarrow H\text{ is
deterministic,}\medskip\\
& \left\vert f(t,y,z)-f(t,y^{\prime},z^{\prime})\right\vert \leq L\left(
\left\vert y-y^{\prime}\right\vert +\left\vert z-z^{\prime}\right\vert
\right)  \quad\text{and there exists a nondecreasing}\medskip\\
& \omega:[0,\infty)\rightarrow\lbrack0,\infty),\quad\text{with }%
\omega(0+)=0\quad\text{such that}\medskip\\
& \left\vert f(t,y,z)-f(s,y,z)\right\vert \leq\omega\left(  |t-s|\right)
\left(  1+|y|+|z|\right)  .
\end{array}
\right.  \label{Assumptions on f}%
\end{equation}
Framework $(\mathrm{A})$ allows random drivers and is the standard setting for
existence and uniqueness of the solution. Framework $(\mathrm{D})$ is the one
needed for the necessity results, where conditions are derived at every time
$t$. The two frameworks are not imposed together. Framework $(\mathrm{D})$ is
a particular case of $(\mathrm{A})$: under $(\mathrm{D})$, $f$ is jointly
continuous in $(t,y,z)$, hence Borel measurable, and, being independent of
$\omega$, it is progressively measurable. Moreover $t\mapsto f(t,0,0)$ is
continuous on $[0,T]$, so setting $c_{0}:=\sup_{t\in\lbrack0,T]}\left\vert
f(t,0,0)\right\vert <\infty$, the integrability condition in $(\mathrm{A})$
holds and $\left\vert f(t,y,z)\right\vert \leq c_{0}+L|y|+L|z|,$ for all
$t,y,z$. Consequently every result stated under $(\mathrm{A})$ also holds
under $(\mathrm{D})$.$\smallskip$

It is well known that, for any fixed $\tau\in(0,T]$ and $\xi\in L^{2}%
(\Omega,\mathcal{F}_{\tau},\mathbb{P},H)$, there is a unique adapted solution
$(Y,Z)$ of Eq.(\ref{bsde}) such that%
\[
\mathbb{E}\left[  \sup\nolimits_{t\in\left[  0,\tau\right]  }|Y_{t}%
|^{2}\right]  <\infty\quad\quad\text{and}\quad\quad\mathbb{E}\left[
%TCIMACRO{\dint _{0}^{\tau}}%
%BeginExpansion
{\displaystyle\int_{0}^{\tau}}
%EndExpansion
|Z_{t}|^{2}dt\right]  <\infty.
\]
This follows from the classical result of Pardoux and Peng
\cite{Pardoux/Peng:90}, whose Picard iteration carries over to $H$-valued
solutions, using the It\^{o} isometry and the martingale representation
theorem for cylindrical Wiener processes (see DaPrato and Zabczyk
\cite{DaPrato/Zabczyk:14}). For $H$-valued backward equations with an
unbounded generator see Hu and Peng \cite{Hu/Peng:91}, and for a systematic
presentation of the finite-dimensional theory see Pardoux and R\u{a}\c{s}canu
\cite{Pardoux/Rascanu:14}. We use the classical a priori estimate: if $(Y,Z)$
and $(Y^{\prime},Z^{\prime})$ solve Eq.(\ref{bsde}) with data $(\xi,f)$ and
$(\xi^{\prime},f^{\prime})$ on an interval $[\sigma,\tau]$,%
\begin{equation}%
\begin{array}
[c]{l}%
\mathbb{E}\left[  \sup\limits_{\sigma\leq t\leq\tau}|Y_{t}-Y_{t}^{\prime}%
|^{2}\right]  +\mathbb{E}\left[
%TCIMACRO{\dint _{\sigma}^{\tau}}%
%BeginExpansion
{\displaystyle\int_{\sigma}^{\tau}}
%EndExpansion
|Z_{t}-Z_{t}^{\prime}|^{2}dt\right]  \medskip\\
\quad\quad\quad\quad\leq C\left(  \mathbb{E}\left[  \left\vert \xi-\xi
^{\prime}\right\vert ^{2}\right]  +\mathbb{E}\left[  \left(
%TCIMACRO{\dint _{\sigma}^{\tau}}%
%BeginExpansion
{\displaystyle\int_{\sigma}^{\tau}}
%EndExpansion
|f(t,Y_{t}^{\prime},Z_{t}^{\prime})-f^{\prime}(t,Y_{t}^{\prime},Z_{t}^{\prime
})|dt\right)  ^{2}\right]  \right)  ,
\end{array}
\label{eq:apriori}%
\end{equation}
with $C>0$ depending only on $L$ and $T$.\medskip

We recall some tools from convex analysis. Let $K\subset H$ be a nonempty
closed and convex set. Denote $\Pi_{K}:H\rightarrow\bar{K}=K$ the associated
metric projection, $d_{K}:H\rightarrow\mathbb{R}_{+}$ the distance function,
and let us set
\[
\varphi:H\rightarrow\mathbb{R}_{+}~,\quad\varphi\left(  y\right)  :=d_{K}%
^{2}\left(  y\right)  .
\]
For $p\in K$, we have:

\begin{itemize}
\item $N_{K}(p)=\{\nu:\langle\nu,k-p\rangle\leq0\text{ for all }k\in K\}$ is
the normal cone to $K$ at $p$, and, obviously, $y-\Pi_{K}y\in N_{K}(\Pi_{K}y)$;

\item $T_{K}(p)=\overline{\mathbb{R}_{+}(K-p)}=N_{K}(p)^{\circ}$ is the
tangent cone to $K$ at $p$, and $\operatorname{lin}(T_{K}(p))=T_{K}%
(p)\cap(-T_{K}(p))$;

\item $C_{K}(p,\nu)=T_{K}(p)\cap\nu^{\perp}$ is the critical cone.
\end{itemize}

The function $\varphi$ is convex and Fr\'{e}chet differentiable,
$D\varphi(y)=\nabla\varphi(y)=2(y-\Pi_{K}y)$, the gradient is $2$-Lipschitz
and $\left\vert D\varphi(y)\right\vert =2d_{K}(y)$. In general, $\varphi$ is
not of class $C^{2}$, not even on $H\setminus K$. The following estimates hold.

\begin{lemma}
\label{lem:R} Let $R(a,b)=\varphi(b)-\varphi(a)-\left\langle D\varphi
(a),b-a\right\rangle ,$ with $\varphi$ given above. Then for all
$a,b,c,m,y,k\in H$,

\begin{enumerate}
\item[(i)] $0\leq R(a,b)\leq\left\vert b-a\right\vert ^{2}$,

\item[(ii)] $\left\vert R(m,b)-R(m,c)\right\vert \leq2\max\{\left\vert
b-m\right\vert ,\left\vert c-m\right\vert \}\left\vert b-c\right\vert $,

\item[(iii)] $\left\vert R(m,m+k)-R(y,y+k)\right\vert \leq4\left\vert
m-y\right\vert \left\vert k\right\vert $.
\end{enumerate}
\end{lemma}

\begin{proof}
$(i)\quad$The left inequality follows from convexity. For the right
one,$\smallskip$

$R(a,b)=%
%TCIMACRO{\dint _{0}^{1}}%
%BeginExpansion
{\displaystyle\int_{0}^{1}}
%EndExpansion
\left\langle D\varphi(a+\theta(b-a))-D\varphi(a),b-a\right\rangle d\theta\leq%
%TCIMACRO{\dint _{0}^{1}}%
%BeginExpansion
{\displaystyle\int_{0}^{1}}
%EndExpansion
2\theta|b-a|^{2}d\theta$.$\smallskip$

\noindent$(ii)\quad R(m,b)-R(m,c)=%
%TCIMACRO{\dint _{0}^{1}}%
%BeginExpansion
{\displaystyle\int_{0}^{1}}
%EndExpansion
\left\langle D\varphi(c+\theta(b-c))-D\varphi(m),b-c\right\rangle d\theta
$,$\smallskip$

and $\left\vert c+\theta(b-c)-m\right\vert \leq\max\{\left\vert b-m\right\vert
,\left\vert c-m\right\vert \}$.$\smallskip$

\noindent$(iii)\quad R(m,m+k)-R(y,y+k)=%
%TCIMACRO{\dint _{0}^{1}}%
%BeginExpansion
{\displaystyle\int_{0}^{1}}
%EndExpansion
\left\langle \left(  D\varphi(m+\theta k)-D\varphi(y+\theta k)\right)
-\left(  D\varphi(m)-D\varphi(y)\right)  ,k\right\rangle d\theta$,$\smallskip$

and each bracket has norm at most $2\left\vert m-y\right\vert $.\hfill
\end{proof}

\subsection{The Gaussian It\^{o}
correction\label{precise setup Gaussian Ito correction}}

Let $\gamma=\bigotimes_{k\geq1}N(0,1)$ be the standard Gaussian measure on the
Polish space $\mathbb{R}^{\mathbb{N}}$ of real sequences, and let
$g=(g_{k})_{k\geq1},$ given by $g_{k}\left(  x\right)  :=x_{k}$ be the
coordinate sequence, which under $\gamma$ is a sequence of i.i.d.\ $N(0,1)$
variables. Denote by $E_{\gamma}$ the integration with respect to $\gamma$. We
use this auxiliary space, rather than $\Omega$, because the quantities $Q_{h}$
and $\Gamma_{K}$ defined below are deterministic functions of $(y,z)$, which
are later evaluated at random points. In fact, any probability space carrying
a sequence of i.i.d. $N(0,1)$ random variables can be used. The choice
$\left(  \mathbb{R}^{\mathbb{N}},\gamma\right)  $ is the canonical one, by
Ionescu Tulcea theorem of infinite product of probability measures.

For $z\in L_{2}(\Xi,H)$, the series $zg=\sum_{k=1}^{\infty}g_{k}ze_{k}$
converges in $L^{2}$ and almost surely, and $zg$ is a centred Gaussian vector
in $H$, with covariance $zz^{\ast}$. Thus
\[
\mathbb{E}_{\gamma}\left\vert zg\right\vert ^{2}=\left\vert z\right\vert
^{2},\quad\quad\mathbb{E}_{\gamma}\left\vert zg\right\vert \leq\left\vert
z\right\vert ,
\]
and the support of the law of $zg$ is $\overline{\operatorname{Range}z}$. If
$g^{\prime}$ is an independent copy of $g$, then the following equalities in
law hold:%
\begin{equation}
\left\{
\begin{array}
[c]{cl}%
\left(  i\right)  & \sqrt{s}\,zg+\sqrt{r}\,zg^{\prime}\overset{Law}{=}%
\sqrt{s+r}\,zg,\quad\text{for any }r,s\geq0;\medskip\\
\left(  ii\right)  & z(W_{t+h}-W_{t})\overset{Law}{=}\sqrt{h}\,zg,\quad
\text{for any }h>0.
\end{array}
\right.  \label{law equality}%
\end{equation}
We now define the Gaussian It\^{o} correction:

\begin{definition}
\label{def:Gamma} For $y\in H$, $z\in L_{2}(\Xi,H)$ and $h>0$ let us set:%
\begin{equation}
\left\{
\begin{array}
[c]{ccl}%
Q_{h}(y,z) & := & \dfrac{1}{h}\mathbb{E}_{\gamma}\left[  R(y,y+\sqrt
{h}\,zg)\right]  =\dfrac{\mathbb{E}_{\gamma}\left[  \varphi(y+\sqrt
{h}\,zg)\right]  -\varphi(y)}{h},\medskip\\
\Gamma_{K}(y,z) & := & \liminf_{h\searrow0}Q_{h}(y,z).
\end{array}
\right.  \label{GaussIto correction}%
\end{equation}

\end{definition}

The two expressions of $Q_{h}$ agree because $\mathbb{E}_{\gamma}\left[
\left\langle D\varphi(y),zg\right\rangle \right]  =0$. According to Lemma
\ref{lem:R}-(i), $0\leq Q_{h}\leq\left\vert z\right\vert ^{2}$ and
$0\leq\Gamma_{K}\leq\left\vert z\right\vert ^{2}$. Since $h\mapsto Q_{h}(y,z)$
is continuous on $(0,\infty)$, the lower limit may be taken along rational
$h$, so $\Gamma_{K}$ is also Borel measurable.

\begin{remark}
[Computing $\Gamma_{K}$]\label{rem:Gamma}We list some situations in which
$\Gamma_{K}$ takes a more tractable form, and some of its
properties.$\smallskip$

\noindent$\left(  I\right)  \quad$If $\varphi$ is of class $C^{2}$ in a
neighbourhood of $y$, then
\[
\Gamma_{K}(y,z)=\lim_{h\searrow0}Q_{h}(y,z)=\dfrac{1}{2}\operatorname{Tr}%
(D^{2}\varphi(y)zz^{\ast})=\operatorname{Tr}\left(  (I-D\Pi_{K}(y))zz^{\ast
}\right)  .
\]
This follows from Taylor's formula near $y$, the bound $R(y,y+k)\leq\left\vert
k\right\vert ^{2}$ and the dominated convergence theorem.$\smallskip$

\noindent$\left(  II\right)  \quad$In general, $\Gamma_{K}(y,\cdot)$ is not a
quadratic form, even in finite dimension. To see this, let $\mathcal{E}%
\subset\mathbb{R}^{2}$ be the closed convex wedge of angles $\theta\in
\lbrack0,\pi/4]$,%
\[
K=\mathcal{E}\times(-\infty,0]\subset\mathbb{R}^{3},\quad\Xi=\mathbb{R}%
\quad\text{(so }z\in\mathbb{R}^{3}\text{),}%
\]
and take $y=(0,0,1)$. Since%
\[
\Pi_{K}(x)=(\Pi_{\mathcal{E}}(x_{1},x_{2}),\min(x_{3},0))
\]
and $d_{\mathcal{E}}^{2}$ is positively homogeneous of degree $2$, we have
$R(y,y+k)=d_{\mathcal{E}}^{2}(k_{1},k_{2})+k_{3}^{2}$ whenever $k_{3}\geq-1$,
and $0\leq R(y,y+k)\leq|k|^{2}$ always. Here $zg=Nz$ with $N$ a standard
normal variable. Since
\[
\mathbb{P}(\sqrt{h}\,z_{3}N<-1)\rightarrow0,\quad\text{as}\quad h\rightarrow
0,
\]
and $\left\vert Nz\right\vert ^{2}$ is integrable, the dominated convergence
gives, with $z^{\prime}=(z_{1},z_{2})$,%
\[
\Gamma_{K}(y,z)=\lim_{h\searrow0}Q_{h}(y,z)=\mathbb{E}\left[  d_{\mathcal{E}%
}^{2}(Nz^{\prime})\right]  +z_{3}^{2}=\dfrac{1}{2}\left(  d_{\mathcal{E}}%
^{2}(z^{\prime})+d_{\mathcal{E}}^{2}(-z^{\prime})\right)  +z_{3}^{2}.
\]
If this $\Gamma_{K}$ were a quadratic form of the type $\langle Az,z\rangle$,
then $\Gamma_{K}(y,u)+\Gamma_{K}(y,v)$ would equal $\operatorname{Tr}A$
restricted to $\mathbb{R}^{2}\times\{0\},$ for every orthonormal basis $(u,v)$
of $\mathbb{R}^{2}\times\{0\}$. Writing now $e_{\theta}:=(\cos\theta
,\sin\theta,0)$, an elementary computation gives:%
\[
\left\{
\begin{array}
[c]{l}%
\Gamma_{K}(y,e_{0})+\Gamma_{K}(y,e_{\pi/2})=\dfrac{5}{4}\quad\text{and}%
\medskip\\
\Gamma_{K}(y,e_{\pi/8})+\Gamma_{K}(y,e_{5\pi/8})=\dfrac{1}{2}+\sin^{2}%
\dfrac{3\pi}{8}=\dfrac{4+\sqrt{2}}{4},
\end{array}
\right.
\]
which is a contradiction.$\smallskip$

\noindent$\left(  III\right)  \quad$On $K$, $\Gamma_{K}\geq0,$ while
$\left\langle y-\Pi_{K}y,f\right\rangle =0$. So the condition of Theorem
\ref{thm:main} only concerns $y\notin K$.
\end{remark}

\subsection{Viability and its implications\label{sec:def}}

\begin{definition}
\label{def:viab} A closed set $K\subset H$ is viable for $f$ if, for every
$\tau\in(0,T]$ and every $\xi\in L^{2}(\Omega,\mathcal{F}_{\tau}%
,\mathbb{P},H)$ with $\xi\in K$ a.s., the solution of Eq.(\ref{bsde}) on
$[0,\tau]$ satisfies $\mathbb{P}(Y_{t}\in K,\text{ for all }t\in\lbrack
0,\tau])=1$.
\end{definition}

Since $Y$ is continuous and $K$ closed, viability amounts to $Y_{t}\in K$
a.s.\ for each $t$. The variable horizon $\tau$ is needed to obtain conditions
at every time $t$ when $f$ is deterministic.

\begin{proposition}
[Viability forces convexity]\label{prop:convex} Under Assumption
(\ref{Assumptions on f}-$(\mathrm{A})$), if a closed set $K$ is viable, then
$K$ is convex.
\end{proposition}

\begin{proof}
The argument is that of Buckdahn, Quincampoix, R\u{a}\c{s}canu
\cite[Theorem~2.4]{Buckdahn/Quincampoix/Rascanu:00}, also used for BSDEs with
jumps in Zhu \cite[Theorem~2.5]{Zhu:10}. Consider $a,b\in K$, $\lambda
\in(0,1)$, $\tau\in(0,T]$, and $0<h<\tau$. Let $q_{\lambda}$ be the $\lambda
$-quantile of $N(0,1)$ and
\[
A=\{\left\langle e_{1},W_{\tau}-W_{\tau-h}\right\rangle _{\Xi}\leq q_{\lambda
}\sqrt{h}\},
\]
so that $\mathbb{P}(A)=\lambda$ and $A$ is independent of $\mathcal{F}%
_{\tau-h}$. Let $\xi=a\mathbf{1}_{A}+b\mathbf{1}_{A^{c}}\in K$. Then
$\mathbb{E}\left[  \xi|\mathcal{F}_{\tau-h}\right]  =c:=\lambda a+(1-\lambda
)b,$ and
\begin{align*}
\mathbb{E}\left\vert Y_{\tau-h}-c\right\vert  &  \leq\mathbb{E}%
%TCIMACRO{\dint _{\tau-h}^{\tau}}%
%BeginExpansion
{\displaystyle\int_{\tau-h}^{\tau}}
%EndExpansion
\left\vert f(r,Y_{r},Z_{r})\right\vert dr\\
&  \leq\left(  h\mathbb{E}%
%TCIMACRO{\dint _{\tau-h}^{\tau}}%
%BeginExpansion
{\displaystyle\int_{\tau-h}^{\tau}}
%EndExpansion
\left\vert f(r,0,0)\right\vert ^{2}dr\right)  ^{1/2}+Lh\left(  \mathbb{E}%
\sup_{r\in\left[  \tau-h,\tau\right]  }\left\vert Y_{r}\right\vert
^{2}\right)  ^{1/2}+L\sqrt{h}\left(  \mathbb{E}%
%TCIMACRO{\dint _{\tau-h}^{\tau}}%
%BeginExpansion
{\displaystyle\int_{\tau-h}^{\tau}}
%EndExpansion
\left\vert Z_{r}\right\vert ^{2}dr\right)  ^{1/2}.
\end{align*}
But $\mathbb{E}\sup\left\vert Y\right\vert ^{2}+\mathbb{E}\int\left\vert
Z\right\vert ^{2}dr$ is bounded uniformly in $h$, since $\left\vert
\xi\right\vert \leq\left\vert a\right\vert +\left\vert b\right\vert $. Hence
$Y_{\tau-h}\rightarrow c$ in $L^{1}$ as $h\rightarrow0$. Since $Y_{\tau-h}\in
K$ a.s.\ and $K$ is closed, it follows that $c\in K$ and, as a consequence,
$K\subset H$ is a convex set and the proof is complete.\hfill
\end{proof}

We comment briefly on viability versus $\varepsilon$-viability.

\begin{remark}
In the forward controlled setting of Buckdahn, Quincampoix and Tessitore
\cite{Buckdahn/Quincampoix/Tessitore:08} and Goreac \cite{Goreac:08},
$\varepsilon$-viability (approximate viability) asks, roughly, that for every
$\varepsilon>0$ some control keeps the state $\varepsilon$-close to $K$, and
it differs from viability because an infimum over controls need not be
attained. An uncontrolled BSDE has no such freedom. The natural approximate
notion, \textquotedblleft$\mathbb{E}\left[  d_{K}^{2}(\xi)\right]  \leq\delta$
implies $\sup_{t}\mathbb{E}\left[  d_{K}^{2}(Y_{t})\right]  \leq\varepsilon
$\textquotedblright, is equivalent to viability: taking $\delta=0$ gives
viability, and conversely Lemma~\ref{lem:contraction} below gives $\sup
_{t}\mathbb{E}\left[  d_{K}^{2}(Y_{t})\right]  \leq e^{(2L+L^{2})T}\delta$.
Consequently, $\varepsilon$-viability is relevant only for controlled BSDEs.
\end{remark}

\begin{remark}
\label{rem:f0} For $f=0$, $Y_{t}=\mathbb{E}[\xi|\mathcal{F}_{t}]\in K$, so
every closed convex $K$ is viable. Convexity is the framework in which the
condition bears only on the driver.
\end{remark}

\section{Main viability result\label{sec:main}}

\begin{theorem}
\label{thm:main} Let Assumptions (\ref{Assumptions on f}-$(\mathrm{D})$) hold
and let $K\subset H$ be a nonempty closed and convex set. The following
assertions are equivalent.

\begin{enumerate}
\item[(a)] $K$ is viable for $f$.

\item[(b)] There exists $C\geq0$ such that, for all $t\in\lbrack0,T]$, $y\in
H$, $z\in L_{2}(\Xi,H)$,%
\begin{equation}
2\left\langle y-\Pi_{K}y,f(t,y,z)\right\rangle \leq\Gamma_{K}(y,z)+Cd_{K}%
^{2}(y). \label{eq:b}%
\end{equation}

\item[(c)] There exist $C\geq0$ and $\varepsilon\colon(0,1]\rightarrow
\lbrack0,\infty),$ with $\varepsilon(h)\rightarrow0$, as $h\rightarrow0$, such
that for all $t,y,z$ and $h\in(0,1]$,%
\begin{equation}
2\left\langle y-\Pi_{K}y,f(t,y,z)\right\rangle \leq Q_{h}(y,z)+Cd_{K}%
^{2}(y)+\varepsilon(h)\left(  1+|y|^{2}+|z|^{2}\right)  . \label{eq:c}%
\end{equation}

\end{enumerate}

If (a) holds, then (b) holds with $C=2L+L^{2}$.
\end{theorem}

Condition $(c)$ implies $(b)$, by taking the lower limit as $h\searrow0$. The
proof of the other implications occupies the rest of this section:
$(a)\Rightarrow(b)$ in Subsection \ref{sec:nec} (necessity condition),
$(b)\Rightarrow(c)$ at the end of the same Subsection \ref{sec:nec}, and
$(c)\Rightarrow(a)$ in Subsection \ref{sec:suff}.

Note that condition $(c)$ can be rewritten as a one-step contraction property:
up to a change of $C$ and $\varepsilon$, it is equivalent to
\[
d_{K}^{2}\left(  y+h\,f(t,y,z)\right)  \leq(1+Ch)\mathbb{E}_{\gamma}\left[
d_{K}^{2}\left(  y+\sqrt{h}\,zg\right)  \right]  +h\varepsilon(h)\left(
1+|y|^{2}+|z|^{2}\right)  ,
\]
that is, one backward Euler step started from a Gaussian terminal value does
not increase the squared distance faster than $1+Ch$. The equivalence follows
from%
\[
\left\{
\begin{array}
[c]{l}%
\varphi(y+hf)=\varphi(y)+2h\left\langle y-\Pi_{K}y,f\right\rangle
+O(h^{2}|f|^{2})\quad\quad\text{and}\medskip\\
\mathbb{E}_{\gamma}\left[  \varphi(y+\sqrt{h}\,zg)\right]  =\varphi
(y)+hQ_{h}(y,z),\quad\quad\text{with}\quad Q_{h}\leq\left\vert z\right\vert
^{2}.
\end{array}
\right.
\]

\subsection{Necessity condition\label{sec:nec}}

We first prove two auxiliary results, and after that, we continue to prove the
assertions of Theorem \ref{thm:main}.

\begin{lemma}
[Distance contraction]\label{lem:contraction} Let Assumption
(\ref{Assumptions on f}-$(\mathrm{D})$) hold and let $K\subset H$ be nonempty,
closed and convex. Then $K$ is viable if and only if, for every $\tau$, every $\xi\in L^{2}(\Omega,\mathcal{F}_{\tau},\mathbb{P},H)$
and every $t\leq\tau$,
\begin{equation}
\mathbb{E}\left[  d_{K}^{2}(Y_{t})\right]  \leq e^{(2L+L^{2})(\tau
-t)}\mathbb{E}\left[  d_{K}^{2}(\xi)\right]  . \label{eq:contraction}%
\end{equation}

\end{lemma}

\begin{proof}
If (\ref{eq:contraction}) holds and $\xi\in K$, then $\mathbb{E}\left[
d_{K}^{2}(Y_{t})\right]  =0$. Conversely, let $\xi^{\prime}=\Pi_{K}\xi$, which
is $\mathcal{F}_{\tau}$-measurable with values in $K$, and let $(Y^{\prime
},Z^{\prime})$ be the corresponding solution, so that $Y_{t}^{\prime}\in K$.
Then $d_{K}(Y_{t})\leq\left\vert Y_{t}-Y_{t}^{\prime}\right\vert $. Let
$\delta Y:=Y-Y^{\prime}$ and $\delta Z:=Z-Z^{\prime}$. It\^{o}'s formula for
$\left\vert \delta Y\right\vert ^{2}$ and the Lipschitz property give%
\[
\mathbb{E}\left[  \left\vert \delta Y_{t}\right\vert ^{2}\right]
+\mathbb{E}\left[  \int_{t}^{\tau}\left\vert \delta Z_{s}\right\vert
^{2}ds\right]  \leq\mathbb{E}\left[  \left\vert \xi-\xi^{\prime}\right\vert
^{2}\right]  +2L\mathbb{E}\left[  \int_{t}^{\tau}\left(  |\delta Y_{s}%
|^{2}+|\delta Y_{s}||\delta Z_{s}|\right)  ds\right]  ,
\]
and $2L\left\vert \delta Y\right\vert \left\vert \delta Z\right\vert \leq
L^{2}\left\vert \delta Y\right\vert ^{2}+\left\vert \delta Z\right\vert ^{2}$.
Gronwall's lemma gives%
\[
\mathbb{E}\left[  \left\vert \delta Y_{t}\right\vert ^{2}\right]  \leq
e^{(2L+L^{2})(\tau-t)}\mathbb{E}\left[  \left\vert \xi-\xi^{\prime}\right\vert
^{2}\right]  =e^{(2L+L^{2})(\tau-t)}\mathbb{E}\left[  d_{K}^{2}(\xi)\right]
.
\]
The proof of Lemma \ref{lem:contraction} is now complete.\hfill
\end{proof}

\begin{lemma}
[Short-time Gaussian expansion]\label{lem:shorttime} Let Assumption
(\ref{Assumptions on f}-$(\mathrm{D})$) hold. For $y\in H$, $z\in L_{2}%
(\Xi,H)$, $\tau\in(0,T]$ and $0<h\leq\min(\tau,1)$, let $(Y,Z)$ solve
(\ref{bsde}) with the terminal condition $\xi=y+z(W_{\tau}-W_{\tau-h})$. Then
$Y_{\tau-h}$ is deterministic and
\begin{equation}
\left\vert Y_{\tau-h}-y-hf(\tau,y,z)\right\vert \leq Ch\left(  \omega
(h)+\sqrt{h}\right)  \left(  1+\left\vert y\right\vert +\left\vert
z\right\vert \right)  , \label{increment estimate}%
\end{equation}
with a positive constant $C$ depending only on $L$, $T$, $c_{0}$.
\end{lemma}

\begin{proof}
We first show that $Y_{\tau-h}$ is deterministic. Let $\tilde{W}_{s}%
=W_{s}-W_{\tau-h}$ for $s\in\lbrack\tau-h,\tau]$, and let $(\mathcal{G}_{s})$
be the completion of the filtration generated by $\tilde{W}$. Since $W$ has
independent increments, $\tilde{W}$ is a cylindrical Wiener process both with
respect to $(\mathcal{G}_{s})$ and with respect to $(\mathcal{F}_{s}%
)_{s\in\lbrack\tau-h,\tau]}$, and $\mathcal{G}_{s}\subset\mathcal{F}_{s}$. The
terminal value $\xi=y+z\tilde{W}_{\tau}$ is $\mathcal{G}_{\tau}$-measurable
and $f$ is deterministic. The existence theorem, applied on $[\tau-h,\tau]$ in
the filtration $(\mathcal{G}_{s})$, gives a $(\mathcal{G}_{s})$-adapted
solution $(Y^{\mathcal{G}},Z^{\mathcal{G}})$. A $(\mathcal{G}_{s})_{s}%
$-progressively measurable process is $(\mathcal{F}_{s})$-progressively
measurable, and the stochastic integral of $Z^{\mathcal{G}}$ with respect to
$\tilde{W}$ is the same in both filtrations (this holds for elementary
integrands, and extends by the It\^{o} isometry). Hence $(Y^{\mathcal{G}%
},Z^{\mathcal{G}})$ also solves the equation in $(\mathcal{F}_{s})_{s}$. The
restriction of $(Y,Z)$ to $[\tau-h,\tau]$ solves the same equation, so by
uniqueness $Y=Y^{\mathcal{G}}$ on $[\tau-h,\tau]$. Finally $\mathcal{G}%
_{\tau-h}$ contains only null sets and their complements, so $Y_{\tau
-h}=Y_{\tau-h}^{\mathcal{G}}$ is a.s.\ constant.

We now prove (\ref{increment estimate}). The pair $\hat{Y}_{r}=y+z(W_{r}%
-W_{\tau-h})$, $\hat{Z}_{r}=z$ solves the BSDE with driver $0$ and the same
terminal value. By (\ref{eq:apriori}), we have%
\[
\mathbb{E}\left[  \sup_{r\in\left[  \tau-h,\tau\right]  }|Y_{r}-\hat{Y}%
_{r}|^{2}\right]  +\mathbb{E}\left[
%TCIMACRO{\dint _{\tau-h}^{\tau}}%
%BeginExpansion
{\displaystyle\int_{\tau-h}^{\tau}}
%EndExpansion
|Z_{r}-z|^{2}dr\right]  \leq C\mathbb{E}\left[  \left(  \int_{\tau-h}^{\tau}%
|f(r,\hat{Y}_{r},z)|dr\right)  ^{2}\right]  \leq Ch^{2}(1+|y|+|z|)^{2}.
\]
Taking expectations in Eq.(\ref{bsde}), $Y_{\tau-h}=y+\mathbb{E}\int_{\tau
-h}^{\tau}f(r,Y_{r},Z_{r})dr$. The difference between the integral and
$hf(\tau,y,z)$ is bounded by
\[
\int_{\tau-h}^{\tau}\omega(\tau-r)(1+|y|+|z|)dr+L\mathbb{E}\int_{\tau-h}%
^{\tau}\left(  |Y_{r}-\hat{Y}_{r}|+|\hat{Y}_{r}-y|+|Z_{r}-z|\right)  dr.
\]
The first term is at most $h\omega(h)(1+|y|+|z|)$. Next,%
\[
\left\{
\begin{array}
[c]{l}%
\mathbb{E}\left[  |Y_{r}-\hat{Y}_{r}|\right]  \leq Ch(1+|y|+|z|),\quad
\mathbb{E}\left\vert \hat{Y}_{r}-y\right\vert \leq\sqrt{h}|z|,\quad
\quad\text{and}\medskip\\
\mathbb{E}%
%TCIMACRO{\dint _{\tau-h}^{\tau}}%
%BeginExpansion
{\displaystyle\int_{\tau-h}^{\tau}}
%EndExpansion
|Z_{r}-z|dr\leq\sqrt{h}\left(  \mathbb{E}%
%TCIMACRO{\dint _{\tau-h}^{\tau}}%
%BeginExpansion
{\displaystyle\int_{\tau-h}^{\tau}}
%EndExpansion
|Z_{r}-z|^{2}dr\right)  ^{1/2}\leq Ch^{3/2}(1+|y|+|z|).
\end{array}
\right.
\]
The proof of Lemma \ref{lem:shorttime} is now complete.\hfill\bigskip
\end{proof}

\begin{proof}
[Proof of Theorem \ref{thm:main}, $(a)\Rightarrow(b)$]Let $C_{0}=2L+L^{2}$.
Fix $t\in(0,T]$, $y$, $z$, and apply Lemma \ref{lem:contraction} with $\tau=t$
and the terminal value of Lemma \ref{lem:shorttime}. Since $\xi$ has the law
of $y+\sqrt{h}\,zg$,
\[
\varphi(Y_{t-h})\leq e^{C_{0}h}\mathbb{E}_{\gamma}\left[  \varphi(y+\sqrt
{h}\,zg)\right]  =e^{C_{0}h}\left(  \varphi(y)+hQ_{h}(y,z)\right)  .
\]
According to Lemma \ref{lem:shorttime} and Lemma \ref{lem:R}-$(i)$, with
$v=Y_{t-h}-y=hf(t,y,z)+e_{h}$,
\[
\varphi(Y_{t-h})\geq\varphi(y)+\left\langle D\varphi(y),v\right\rangle
\geq\varphi(y)+2h\left\langle y-\Pi_{K}y,f(t,y,z)\right\rangle -2d_{K}%
(y)|e_{h}|.
\]
Since $e^{C_{0}h}-1\leq C_{0}h+O(h^{2})$ and $Q_{h}\leq|z|^{2}$, we obtain
\[
2\left\langle y-\Pi_{K}y,f(t,y,z)\right\rangle \leq Q_{h}(y,z)+C_{0}%
\varphi(y)+\frac{2d_{K}(y)|e_{h}|}{h}+O(h)\left(  \varphi(y)+|z|^{2}\right)
.
\]
By Lemma \ref{lem:shorttime}, $|e_{h}|/h\rightarrow0$. Taking the lower limit
as $h\searrow0$ leads us to (\ref{eq:b}), with $C=C_{0},$ for $t\in(0,T]$. The
case $t=0$ follows by continuity in $t$ of the left side and the first
implication of Theorem \ref{thm:main} is complete. \hfill\bigskip
\end{proof}

In order to advance from the pointwise to the uniform condition, we first give
a lemma involving a Gaussian averaging. The function $\varphi=d_{K}^{2}$ is
only of class $C^{1,1}$, so there is no second-order Taylor formula.
$\Gamma_{K}$ is only a lower limit, and the viability condition $(b)$ of
Theorem \ref{thm:main} is pointwise. The time discretization, however, needs
an inequality that is uniform in the step $h$, namely condition $(c)$.

The averaging lemma provides the link. It states that the finite difference
$Q_{h}(y,z)$ dominates the average of $\Gamma_{K}$ along the Gaussian flow
$s\mapsto y+\sqrt{s}\,zg$, $s\in(0,h)$. It is an integrated substitute for
Taylor's formula. The inequality goes in the right direction for sufficiency:
a lower bound on $\Gamma_{K}$ at all points gives a lower bound on $Q_{h}$ at
every point.

\begin{lemma}
[Gaussian averaging]\label{lem:averaging}Let $y\in H$, $z\in L_{2}(\Xi,H)$,
and $h>0$. Consider now $y_{s}:=y+\sqrt{s}\,zg$, for $s\geq0$. The map
$(s,g)\mapsto\Gamma_{K}(y_{s},z)$ is measurable, and%
\[
Q_{h}(y,z)\geq\frac{1}{h}\int_{0}^{h}\mathbb{E}_{\gamma}\left[  \Gamma
_{K}\left(  y+\sqrt{s}\,zg,z\right)  \right]  ds.
\]

\end{lemma}

\begin{proof}
Let us denote $F(s):=\mathbb{E}_{\gamma}\left[  \varphi(y_{s})\right]  ,$ for
all $s\geq0$. We split the proof into four steps.

\textit{Step 1 (a semigroup identity). }Let $g^{\prime}$ be an independent
copy of $g$, defined on the product space with measure $\gamma\otimes\gamma$.
For $s,r\geq0$ with $s+r>0$, the random variables $(\sqrt{s}\,g_{k}+\sqrt
{r}\,g_{k}^{\prime})/\sqrt{s+r}$ are i.i.d.\ $N(0,1)$, and $z(\sqrt
{s}\,g+\sqrt{r}\,g^{\prime})=\sqrt{s}\,zg+\sqrt{r}\,zg^{\prime}$ a.s., by
linearity of the limits defining these series. Consequently,%
\[
y+\sqrt{s+r}\,zg\overset{Law}{=}y_{s}+\sqrt{r}\,zg^{\prime}%
\]
Now, since $\varphi(x)\leq2|x|^{2}+2d_{K}^{2}(0)$ and $\mathbb{E}_{\gamma
}\left[  |zg|^{2}\right]  =|z|^{2}$, all the below integrals are finite, and
Fubini's theorem gives
\[
F(s+r)-F(s)=\mathbb{E}_{\gamma}\left[  \mathbb{E}_{g^{\prime}}\varphi\left[
y_{s}+\sqrt{r}\,zg^{\prime}\right]  -\varphi(y_{s})\right]  =r\mathbb{E}%
_{\gamma}\left[  Q_{r}(y_{s},z)\right]  ,
\]
where the last equality is the definition of $Q_{r}$ at the point $y_{s}%
$.$\smallskip$

\textit{Step 2 (regularity of }$F$\textit{). }Since $\varphi$ is convex and
$D\varphi$ is $2$-Lipschitz, $0\leq R(a,b)\leq\left\vert b-a\right\vert ^{2}$.
Since $\mathbb{E}_{\gamma}\left[  \left\langle D\varphi(x),zg\right\rangle
\right]  =0$, we have
\[
Q_{r}(x,z)=r^{-1}\mathbb{E}_{\gamma}\left[  R(x,x+\sqrt{r}\,zg)\right]  ,
\]
hence $0\leq Q_{r}(x,z)\leq|z|^{2}$, for all $x$. According to \textit{Step
1}, $0\leq F(s+r)-F(s)\leq r\left\vert z\right\vert ^{2}$. Thus $F$ is
nondecreasing and $|z|^{2}$-Lipschitz, hence absolutely continuous,
differentiable at a.e.\ $s$, and
\[
hQ_{h}(y,z)=F(h)-F(0)=\int_{0}^{h}F^{\prime}(s)\,ds,
\]
where the first equality is the definition of $Q_{h}$, since $y_{0}%
=y$.$\smallskip$

\textit{Step 3 (measurability issues). }For fixed $r>0$, the map $x\mapsto
Q_{r}(x,z)$ is continuous on $H$, by dominated convergence, and $r\mapsto
Q_{r}(x,z)$ is continuous on $(0,\infty)$. Consequently,%
\[
\Gamma_{K}(x,z)=\liminf_{r\searrow0,\,r\in\mathbb{Q}}Q_{r}(x,z)\quad\text{is a
Borel function of }x\text{.}%
\]
Since $(s,g)\mapsto y_{s}$ is measurable, so is $(s,g)\mapsto\Gamma_{K}%
(y_{s},z)$, and it takes values in $\left[  0,|z|^{2}\right]  $.$\smallskip$

\textit{Step 4 (Fatou's Lemma). }Let $s$ be a differentiability point of $F$,
and let $r_{j}\searrow0$. According to \textit{Step 1},%
\[
F^{\prime}(s)=\lim_{j\rightarrow\infty}\frac{F(s+r_{j})-F(s)}{r_{j}}%
=\lim_{j\rightarrow\infty}\mathbb{E}_{\gamma}\left[  Q_{r_{j}}(y_{s}%
,z)\right]  \geq\mathbb{E}_{\gamma}\left[  \liminf_{j\rightarrow\infty
}Q_{r_{j}}(y_{s},z)\right]  \geq\mathbb{E}_{\gamma}\left[  \Gamma_{K}%
(y_{s},z)\right]  ,
\]
by Fatou's lemma, which applies since $Q_{r_{j}}\geq0$, and since the lower
limit along a sequence dominates the lower limit as $r\downarrow0$.
Integrating over $s\in(0,h)$ and using \textit{Step 2,} we get $hQ_{h}%
(y,z)\geq\int_{0}^{h}\mathbb{E}_{\gamma}\left[  \Gamma_{K}(y_{s},z)\right]
\,ds$. Divide by $h$ and the proof of Lemma \ref{lem:averaging} is now
complete.\hfill\bigskip
\end{proof}

Recall that, in Lemma \ref{lem:averaging}, $F(s)=\mathbb{E}_{\gamma}%
\varphi(y+\sqrt{s}\,zg)$ is the heat semigroup in the directions of $z$,
applied to $\varphi$ and evaluated at $y$. Step 1 is the semigroup property,
and $F^{\prime}(s)$ plays the role of the generator, that is, of $\frac{1}%
{2}\operatorname{Tr}(D^{2}\varphi\,zz^{\ast})$ in the smooth case. When
$\varphi$ is of class $C^{2}$ on $H$, with a bounded and continuous second
derivative, $\Gamma_{K}(x,z)=\frac{1}{2}\operatorname{Tr}(D^{2}\varphi
(x)zz^{\ast})$, the lower limit is a limit, and the inequality of the lemma
becomes an equality. In general, the lemma keeps only the inequality that
passes through Fatou's lemma. This is exactly the direction used to pass from
the pointwise condition $(b)$ to the uniform condition $(c)$.\bigskip

\begin{proof}
[Proof of Theorem \ref{thm:main}, $(b)\Rightarrow(c)$]Let $t\in\lbrack0,T]$,
$y\in H$, $z\in L_{2}(\Xi,H)$ and $h\in(0,1]$, and let $y_{s}:=y+\sqrt{s}\,zg$,
for $s\in(0,h)$. Condition (\ref{eq:b}), at the point $(t,y_{s},z)$, gives%
\[
\Gamma_{K}(y_{s},z)\geq\left\langle D\varphi(y_{s}),f(t,y_{s},z)\right\rangle
-C\varphi(y_{s}).
\]
Since $D\varphi$ is $2$-Lipschitz, $\left\vert D\varphi(y)\right\vert
=2d_{K}(y)$ and $f$ is $L$-Lipschitz, we have%
\begin{align*}
\left\langle D\varphi(y_{s}),f(t,y_{s},z)\right\rangle  &  \geq\left\langle
D\varphi(y),f(t,y,z)\right\rangle -2L\sqrt{s}\,d_{K}(y)\left\vert
zg\right\vert \\
&  \quad-2\sqrt{s}\left\vert zg\right\vert \left(  \left\vert
f(t,y,z)\right\vert +L\sqrt{s}\left\vert zg\right\vert \right)  .
\end{align*}
Moreover, $\mathbb{E}_{\gamma}\left[  \varphi(y_{s})\right]  =\varphi
(y)+sQ_{s}(y,z)\leq\varphi(y)+s\left\vert z\right\vert ^{2}$. We take the
expectation $\mathbb{E}_{\gamma}$ and use $\mathbb{E}_{\gamma}\left\vert
zg\right\vert \leq\left\vert z\right\vert $, $\mathbb{E}_{\gamma}\left\vert
zg\right\vert ^{2}=\left\vert z\right\vert ^{2}$ and $s\leq\sqrt{s}$. We
obtain%
\begin{align*}
\mathbb{E}_{\gamma}\left[  \Gamma_{K}(y_{s},z)\right]   &  \geq\left\langle
D\varphi(y),f(t,y,z)\right\rangle -C\varphi(y)\\
&  \quad-\sqrt{s}\left(  2L\,d_{K}(y)\left\vert z\right\vert +2\left\vert
z\right\vert \left\vert f(t,y,z)\right\vert +(2L+C)\left\vert z\right\vert
^{2}\right)  .
\end{align*}
Since $d_{K}(y)\leq\left\vert y\right\vert +d_{K}(0)$ and $\left\vert
f(t,y,z)\right\vert \leq c_{0}+L\left\vert y\right\vert +L\left\vert
z\right\vert $, the last bracket is at most $C_{1}(1+|y|^{2}+|z|^{2})$, with
$C_{1}$ depending only on $C$, $L$, $c_{0}$ and $d_{K}(0)$. By Lemma
\ref{lem:averaging},%
\begin{align*}
Q_{h}(y,z)  &  \geq\frac{1}{h}\int_{0}^{h}\mathbb{E}_{\gamma}\left[
\Gamma_{K}(y_{s},z)\right]  ds\\
&  \geq2\left\langle y-\Pi_{K}y,f(t,y,z)\right\rangle -Cd_{K}^{2}%
(y)-C_{1}\left(  1+|y|^{2}+|z|^{2}\right)  \frac{1}{h}\int_{0}^{h}\sqrt
{s}\,ds.
\end{align*}
Since $\frac{1}{h}\int_{0}^{h}\sqrt{s}\,ds=\frac{2}{3}\sqrt{h}\leq\sqrt{h}$,
this is (\ref{eq:c}), with the same constant $C$ and with $\varepsilon
(h):=C_{1}\sqrt{h}$.\hfill
\end{proof}

\subsection{Sufficiency condition\label{sec:suff}}

We first recall the following classical fact on the discretization of $Z$.

\begin{lemma}
\label{lem:Zbar} Let $Z\in L^{2}(\Omega\times\lbrack t,\tau],L_{2}(\Xi,H))$ be
a progressively measurable process. Consider a partition $\pi:=\{t=t_{0}%
<\dots<t_{n}=\tau\}$ of $\left[  t,\tau\right]  $, $I_{i}:=[t_{i},t_{i+1})$,
$h_{i}=t_{i+1}-t_{i}$, and $\bar{Z}_{i}:=h_{i}^{-1}\mathbb{E}\left(
\int_{I_{i}}Z_{r}dr|\mathcal{F}_{t_{i}}\right)  $. Define $\bar{Z}^{\pi}%
:=\sum_{i}\bar{Z}_{i}\mathbf{1}_{I_{i}}$. Then
\[
\mathbb{E}\left[
%TCIMACRO{\dint _{t}^{\tau}}%
%BeginExpansion
{\displaystyle\int_{t}^{\tau}}
%EndExpansion
|Z_{r}-\bar{Z}_{r}^{\pi}|^{2}dr\right]  \rightarrow0,\quad\text{as }\left\vert
\pi\right\vert \rightarrow0,\quad\quad\text{and}\quad\quad\mathbb{E}%
%TCIMACRO{\dint _{t}^{\tau}}%
%BeginExpansion
{\displaystyle\int_{t}^{\tau}}
%EndExpansion
\left\vert \bar{Z}_{r}^{\pi}\right\vert ^{2}dr\leq\mathbb{E}%
%TCIMACRO{\dint _{t}^{\tau}}%
%BeginExpansion
{\displaystyle\int_{t}^{\tau}}
%EndExpansion
\left\vert Z_{r}\right\vert ^{2}dr.
\]

\end{lemma}

\begin{proof}
On $L^{2}(\Omega\times\lbrack t,\tau])$, the map $Z\mapsto\bar{Z}^{\pi}$ is
the orthogonal projection onto processes constant on each $I_{i}$ and
$\mathcal{F}_{t_{i}}$-measurable there, so it has norm $1$. For $Z$ continuous
and bounded, $\mathbb{E}\int_{I_{i}}|Z_{r}-\bar{Z}_{i}|^{2}dr\leq
\mathbb{E}\int_{I_{i}}|Z_{r}-Z_{t_{i}}|^{2}dr$, and the sum tends to $0$ by
dominated convergence. We now conclude the argument by the density of
continuous bounded adapted processes.\hfill\bigskip
\end{proof}

\begin{proof}
[Proof of Theorem \ref{thm:main}, $(c)\Rightarrow(a)$]Fix $\tau$, $\xi\in K$,
with $t<\tau$, and consider the uniform partition $t_{i}=t+ih$ of $[t,\tau]$,
with $h=(\tau-t)/n\leq1$. Denote $f_{r}:=f(r,Y_{r},Z_{r})$, $u_{i}%
:=\mathbb{E}\varphi(Y_{t_{i}})$, and use the notations of Lemma \ref{lem:Zbar}%
. Fix $i$, and denote
\[
\left\{
\begin{array}
[c]{l}%
s:=t_{i},\quad I:=I_{i},\quad\bar{Z}:=\bar{Z}_{i},\quad\Delta W:=W_{t_{i+1}%
}-W_{s},\quad\text{and}\medskip\\
G:=Y_{t_{i+1}},\quad\quad m:=\mathbb{E}\left(  G|\mathcal{F}_{s}\right)
,\quad\quad\text{and}\quad\quad\bar{F}:=\dfrac{1}{h}\mathbb{E}\left(
%TCIMACRO{\dint _{I}}%
%BeginExpansion
{\displaystyle\int_{I}}
%EndExpansion
f_{r}dr~|~\mathcal{F}_{s}\right)  .
\end{array}
\right.
\]
Conditioning Eq.(\ref{bsde}) gives
\[
Y_{s}=m+h\bar{F}\quad\quad\text{and}\quad\quad G-m=\int_{I}Z_{r}dW_{r}-\left(
\int_{I}f_{r}dr-\mathbb{E}\left(  \int_{I}f_{r}dr~|~\mathcal{F}_{s}\right)
\right)  .
\]

\noindent\textit{Step 1 (one-step inequality).} By Lemma \ref{lem:R}-$(i)$,
$\varphi(Y_{s})\leq\varphi(m)+h\left\langle D\varphi(m),\bar{F}\right\rangle
+h^{2}\left\vert \bar{F}\right\vert ^{2}$. Also, we have
\[
\varphi\left(  G\right)  =\varphi\left(  m\right)  +\left\langle
D\varphi\left(  m\right)  ,G-m\right\rangle +R\left(  m,G\right)
\]
Taking the conditional expectation with respect to $\mathcal{F}_{s}$, since
$\mathbb{E}\left(  G-m|\mathcal{F}_{s}\right)  =0$, we get%
\[
\mathbb{E}\left(  \varphi(G)|\mathcal{F}_{s}\right)  =\varphi(m)+\mathbb{E}%
\left(  R(m,G)|\mathcal{F}_{s}\right)  .
\]
Hence%
\begin{equation}
\varphi(Y_{s})\leq\mathbb{E}\left(  \varphi(G)|\mathcal{F}_{s}\right)
-\mathbb{E}\left(  R(m,G)|\mathcal{F}_{s}\right)  +h\left\langle
D\varphi(m),\bar{F}\right\rangle +h^{2}\left\vert \bar{F}\right\vert ^{2}.
\label{eq:onestep}%
\end{equation}

\noindent\textit{Step 2 (the Jensen gap).} Conditionally on $\mathcal{F}_{s}$,
$\bar{Z}\Delta W$ has the law of $\sqrt{h}\,\bar{Z}g$. By Lemma \ref{lem:R}%
-$(ii)\&(iii)$,
\[
\left\{
\begin{array}
[c]{l}%
\mathbb{E}\left(  R(m,G)|\mathcal{F}_{s}\right)  \geq hQ_{h}(Y_{s},\bar
{Z})-\alpha_{i},\quad\text{with}\medskip\\
\alpha_{i}=2\mathbb{E}\left(  \left(  \left\vert G-m\right\vert +\left\vert
\bar{Z}\Delta W\right\vert \right)  \left\vert G-m-\bar{Z}\Delta W\right\vert
~|~\mathcal{F}_{s}\right)  +4h\left\vert \bar{F}\right\vert \mathbb{E}\left(
\left\vert \bar{Z}\Delta W\right\vert ~|~\mathcal{F}_{s}\right)  .
\end{array}
\right.
\]
We used that $\left(  Y_{s},\bar{Z}\right)  $ is $\mathcal{F}_{s}%
$-measurable and $\Delta W$ is independent of $\mathcal{F}_{s}$, so that
$\mathbb{E}\left(  R\left(  Y_{s},Y_{s}+\bar{Z}\Delta W\right)  ~|~\mathcal{F}%
_{s}\right)  =\Psi\left(  Y_{s},\bar{Z}\right)  $ with%
\[
\Psi(y,v)=\mathbb{E}\left[  R(y,y+v\Delta W)\right]  =\mathbb{E}_{\gamma
}\left[  R(y,y+\sqrt{h}\,vg)\right]  =hQ_{h}(y,v),
\]
since $v\Delta W$ has the law of $\sqrt{h}\,vg$ for fixed $v\in L_{2}(\Xi,H)$.
Apply now $(c)$ at the point $(s,Y_{s},\bar{Z})$ and we have%
\[
hQ_{h}\left(  Y_{s},\bar{Z}\right)  \geq h\left\langle D\varphi(Y_{s}%
),f(s,Y_{s},\bar{Z})\right\rangle -Ch\varphi(Y_{s})-h\varepsilon(h)\left(
1+\left\vert Y_{s}\right\vert ^{2}+\left\vert \bar{Z}\right\vert ^{2}\right)
.
\]

\noindent\textit{Step 3 (the drift estimate).} Since $\left\vert
D\varphi(m)-D\varphi(Y_{s})\right\vert \leq2h\left\vert \bar{F}\right\vert $,
we have%
\[
\left\{
\begin{array}
[c]{l}%
h\left\langle D\varphi(m),\bar{F}\right\rangle \leq h\left\langle
D\varphi(Y_{s}),f(s,Y_{s},\bar{Z})\right\rangle +2h^{2}\left\vert \bar
{F}\right\vert ^{2}+\beta_{i},\quad\text{with}\medskip\\
\beta_{i}=2d_{K}(Y_{s})\mathbb{E}\left(  \int_{I}\left(  \omega(h)(1+|Y_{s}%
|+\left\vert \bar{Z}\right\vert )+L|Y_{r}-Y_{s}|+L\left\vert Z_{r}-\bar
{Z}\right\vert \right)  dr~|~\mathcal{F}_{s}\right)  .
\end{array}
\right.
\]
The terms $h\left\langle D\varphi(Y_{s}),f(s,Y_{s},\bar{Z})\right\rangle $
from Steps 2 and 3 cancel in (\ref{eq:onestep}). Taking expectations,%
\begin{equation}
u_{i}\leq u_{i+1}+Chu_{i}+\eta_{i}\quad\text{where}\quad\eta_{i}%
=\mathbb{E}\left[  \alpha_{i}+\beta_{i}+3h^{2}\left\vert \bar{F}\right\vert
^{2}+h\varepsilon(h)(1+\left\vert Y_{s}\right\vert ^{2}+\left\vert \bar
{Z}\right\vert ^{2})\right]  . \label{eq:recursion}%
\end{equation}

\noindent\textit{Step 4 (the errors vanish).} We prove now that $\sum_{i}%
\eta_{i}\rightarrow0,$ as $h\rightarrow0$. According to the Jensen inequality,
$h^{2}\left\vert \bar{F}\right\vert ^{2}\leq h\mathbb{E}\left(  \int_{I}%
|f_{r}|^{2}dr~|~\mathcal{F}_{s}\right)  $, so%
\[
\sum_{i}\mathbb{E}h^{2}\left\vert \bar{F}_{i}\right\vert ^{2}\leq
h\mathbb{E}\int_{t}^{\tau}|f_{r}|^{2}dr\rightarrow0.
\]
Next,%
\[
\sum_{i}h\varepsilon(h)\mathbb{E}\left[  1+|Y_{t_{i}}|^{2}+\left\vert \bar
{Z}_{i}\right\vert ^{2}\right]  \leq\varepsilon(h)\left(  T+T\mathbb{E}\left[
\sup_{r}|Y_{r}|^{2}\right]  +\mathbb{E}\left[  \int_{t}^{\tau}|Z_{r}%
|^{2}dr\right]  \right)  \rightarrow0.
\]
For $\alpha_{i}$, let%
\[
\left\{
\begin{array}
[c]{l}%
a_{i}:=\mathbb{E}\left[  \left\vert G-m-\bar{Z}\Delta W\right\vert
^{2}\right]  \leq2\mathbb{E}\left[
%TCIMACRO{\dint _{I}}%
%BeginExpansion
{\displaystyle\int_{I}}
%EndExpansion
\left\vert Z_{r}-\bar{Z}_{i}\right\vert ^{2}dr\right]  +2h\mathbb{E}\left[
%TCIMACRO{\dint _{I}}%
%BeginExpansion
{\displaystyle\int_{I}}
%EndExpansion
|f_{r}|^{2}dr\right]  ,\medskip\\
b_{i}:=\mathbb{E}\left[  \left(  |G-m|+\left\vert \bar{Z}\Delta W\right\vert
\right)  ^{2}\right]  \leq C\left(  \mathbb{E}\left[
%TCIMACRO{\dint _{I}}%
%BeginExpansion
{\displaystyle\int_{I}}
%EndExpansion
|Z_{r}|^{2}dr\right]  +h\mathbb{E}\left[
%TCIMACRO{\dint _{I}}%
%BeginExpansion
{\displaystyle\int_{I}}
%EndExpansion
|f_{r}|^{2}dr\right]  \right)  .
\end{array}
\right.  \medskip
\]
Apply now the Cauchy--Schwarz inequality, $\sum_{i}2\sqrt{a_{i}b_{i}}%
\leq2(\sum a_{i})^{1/2}(\sum b_{i})^{1/2}\rightarrow0,$ according to Lemma
\ref{lem:Zbar}. The second part of $\alpha_{i}$ satisfies
\[
\sum_{i}4h\mathbb{E}\left[  \left\vert \bar{F}_{i}\right\vert \sqrt
{h}\left\vert \bar{Z}_{i}\right\vert \right]  \leq4\sqrt{h}\left(
\mathbb{E}\left[  \int_{t}^{\tau}|f_{r}|^{2}dr\right]  \right)  ^{1/2}\left(
\mathbb{E}\left[  \int_{t}^{\tau}|Z_{r}|^{2}dr\right]  \right)  ^{1/2}%
\rightarrow0.
\]
Finally, with $Y^{\pi}=\sum_{i}Y_{t_{i}}\mathbf{1}_{I_{i}}$,
\[
\sum_{i}\mathbb{E}\beta_{i}\leq2\mathbb{E}\left[  \sup_{r\in\lbrack t,\tau
]}d_{K}(Y_{r})\left(  \omega(h)\int_{t}^{\tau}\left(  1+|Y_{r}^{\pi
}|+\left\vert \bar{Z}_{r}^{\pi}\right\vert \right)  dr+L\int_{t}^{\tau
}\left\vert Y_{r}-Y_{r}^{\pi}\right\vert dr+L\int_{t}^{\tau}\left\vert
Z_{r}-\bar{Z}_{r}^{\pi}\right\vert dr\right)  \right]  ,
\]
which tends to $0$ by the Cauchy--Schwarz inequality, since $\sup_{r}%
d_{K}(Y)\in L^{2}$, $\mathbb{E}\left(  \int_{t}^{\tau}|Y_{r}-Y_{r}^{\pi
}|dr\right)  ^{2}\rightarrow0$ by the continuity of $Y$ and the Dominated
Convergence Theorem, and $\mathbb{E}\left(  \int_{t}^{\tau}|Z_{r}-\bar{Z}%
_{r}^{\pi}|dr\right)  ^{2}\leq T\mathbb{E}\int_{t}^{\tau}|Z_{r}-\bar{Z}%
_{r}^{\pi}|^{2}dr\rightarrow0$.$\smallskip$

\noindent\textit{Step 5 (discrete Gronwall inequality)}\emph{.} For
$Ch\leq1/2,$ we have that $(1-Ch)^{-1}\leq e^{2Ch}$, and since $\eta_{i}\geq
0$, iterating the recursion given by (\ref{eq:recursion}), we obtain
\[
u_{0}\leq e^{2C(\tau-t)}\left(  u_{n}+\sum_{i}\eta_{i}\right)  .
\]
Here $u_{n}=\mathbb{E}\varphi(\xi)=0$, and $u_{0}=\mathbb{E}\varphi(Y_{t})$
does not depend on $n$. Letting now $n\rightarrow\infty,$ it gives
$\mathbb{E}\varphi(Y_{t})=0$, that is, $Y_{t}\in K$ a.s. Since $t\in
\lbrack0,\tau)$ is arbitrary, $Y$ is continuous and $K$ is closed, $Y_{t}\in
K$ for all $t\in\lbrack0,\tau]$, a.s. The proof is now complete.\hfill
\end{proof}

\begin{remark}
[Finite dimension]For $H=\mathbb{R}^{m}$, at points where $\varphi$ is twice
differentiable, $\Gamma_{K}=\tfrac{1}{2}\operatorname{Tr}(D^{2}\varphi
\,zz^{\ast})$ by Remark~\ref{rem:Gamma}, and Eq.(\ref{eq:b}) becomes $4\langle
y-\Pi_{K}y,f\rangle\leq\operatorname{Tr}(D^{2}d_{K}^{2}(y)zz^{\ast}%
)+2Cd_{K}^{2}(y)$, which is the form of the criterion of Buckdahn,
Quincampoix, R\u{a}\c{s}canu \cite{Buckdahn/Quincampoix/Rascanu:00}.
Theorem~\ref{thm:main} states the condition at every point, which makes it
meaningful in infinite dimension.
\end{remark}

\section{On some sufficient and necessary conditions\label{Some conditions}}

\subsection{A first-order sufficient condition\label{sec:A}}

\begin{theorem}
\label{thm:A} Let Assumption (\ref{Assumptions on f}-$(\mathrm{A})$) be
satisfied, let $K\subset H$ be a nonempty closed and convex set, and suppose that
there exists $C\geq0$ such that, for $d\mathbb{P}%
\otimes dt$-a.e.\ $(\omega,t)$ and all $(y,z)\in H\times L_{2}(\Xi,H)$,%
\[
\left\langle y-\Pi_{K}y,f(t,y,z)\right\rangle \leq Cd_{K}^{2}(y).
\]
Then $K$ is viable.
\end{theorem}

\begin{proof}
Let $\pi_{n}=\{t=t_{0}<\dots<t_{m_{n}}=\tau\}$ be a partition with mesh
tending to $0$, denote $I_{i}:=(t_{i},t_{i+1}]$, and let $Y_{r}^{n}=Y_{t_{i}}$
for $r\in I_{i}$. The process $Y^{n}$ is left-continuous and adapted, hence
predictable. Since $\varphi(Y_{\tau})-\varphi(Y_{t})$ telescopes, we get%
\begin{equation}
\varphi(Y_{\tau})-\varphi(Y_{t})=S_{n}^{1}+S_{n}^{2},\quad\text{where}\quad
S_{n}^{1}:=\sum_{i}\langle D\varphi(Y_{t_{i}}),Y_{t_{i+1}}-Y_{t_{i}}%
\rangle,\quad S_{n}^{2}:=\sum_{i}R(Y_{t_{i}},Y_{t_{i+1}}). \label{eq:riemannA}%
\end{equation}
From the backward equation, $Y_{t_{i+1}}-Y_{t_{i}}=-\int_{I_{i}}f_{r}%
dr+\int_{I_{i}}Z_{r}dW_{r}$. Since $D\varphi(Y_{t_{i}})$ is $\mathcal{F}%
_{t_{i}}$-measurable, it can be taken inside the stochastic integral over
$I_{i}$, and we obtain%
\begin{equation}
S_{n}^{1}=-\int_{t}^{\tau}\left\langle D\varphi(Y_{r}^{n}),f_{r}\right\rangle
dr+\int_{t}^{\tau}\left\langle Z_{r}^{\ast}D\varphi(Y_{r}^{n}),dW_{r}%
\right\rangle . \label{eq:S1}%
\end{equation}

Pathwise, $Y$ is continuous, so $Y_{r}^{n}\rightarrow Y_{r}$ for every
$r\in(t,\tau]$ and $\sup_{r}\left\vert Y_{r}^{n}\right\vert \leq\sup
_{r}\left\vert Y_{r}\right\vert <\infty$. Since
\[
\left\vert D\varphi(a)-D\varphi(b)\right\vert \leq2\left\vert a-b\right\vert
\quad\quad\text{and}\quad\quad\left\vert D\varphi(a)\right\vert \leq2\left(
|a|+d_{K}(0)\right)  ,
\]
the dominated convergence theorem (pathwise, using $\int_{t}^{\tau}%
|f_{r}|dr<\infty$ and $\int_{t}^{\tau}|Z_{r}|^{2}dr<\infty$ a.s.) gives,
almost surely,%
\begin{equation}
\int_{t}^{\tau}\left\langle D\varphi(Y_{r}^{n}),f_{r}\right\rangle
dr\rightarrow\int_{t}^{\tau}\left\langle D\varphi(Y_{r}),f_{r}\right\rangle
dr,\quad\quad\text{and}\quad\quad\int_{t}^{\tau}|\Delta_{r}^{n}|^{2}%
dr\rightarrow0, \label{eq:conv}%
\end{equation}
where $\Delta^{n}:=Z^{\ast}\left(  D\varphi(Y^{n})-D\varphi(Y)\right)
$.$\smallskip$

For the second limit note that $\left\vert \Delta_{r}^{n}\right\vert
\leq\left\vert Z_{r}\right\vert \left\vert D\varphi(Y_{r}^{n})-D\varphi
(Y_{r})\right\vert \leq2|Z_{r}|\left\vert Y_{r}^{n}-Y_{r}\right\vert $, which
is dominated by $4|Z_{r}|\sup_{s}|Y_{s}|$. The stochastic integrals converge
in probability. Indeed, fix $\varepsilon>0$ and $\delta>0$, and let%
\[
\varsigma_{n}:=\inf\left\{  s\in\lbrack t,\tau]:\int_{t}^{s}|\Delta_{r}%
^{n}|^{2}dr\geq\delta\right\}  \wedge\tau,
\]
with $\inf\emptyset=\tau$. Since $s\mapsto\int_{t}^{s}|\Delta_{r}^{n}|^{2}dr$
is continuous, $\int_{t}^{\varsigma_{n}}|\Delta_{r}^{n}|^{2}dr\leq\delta$, and
$\varsigma_{n}=\tau$ on the event $\{\int_{t}^{\tau}|\Delta_{r}^{n}%
|^{2}dr<\delta\}$. Hence
\[
\mathbb{P}\left(  \left\vert \int_{t}^{\tau}\left\langle \Delta_{r}^{n}%
,dW_{r}\right\rangle \right\vert >\varepsilon\right)  \leq\mathbb{P}\left(
\int_{t}^{\tau}|\Delta_{r}^{n}|^{2}dr\geq\delta\right)  +\mathbb{P}\left(
\left\vert \int_{t}^{\varsigma_{n}}\left\langle \Delta_{r}^{n},dW_{r}%
\right\rangle \right\vert >\varepsilon\right)  .
\]
The integrand $\Delta^{n}\mathbf{1}_{[t,\varsigma_{n}]}$ is predictable with
$\mathbb{E}\int_{t}^{\tau}|\Delta_{r}^{n}|^{2}\mathbf{1}_{[t,\varsigma_{n}%
]}(r)dr\leq\delta$, so, by Chebyshev's inequality and the It\^{o} isometry,
the last probability is bounded by $\delta/\varepsilon^{2}$. Letting
$n\rightarrow\infty$ with $\delta$ fixed and using the convergences
(\ref{eq:conv}),%
\[
\limsup_{n\rightarrow\infty}\mathbb{P}\left(  \left\vert \int_{t}^{\tau
}\left\langle \Delta_{r}^{n},dW_{r}\right\rangle \right\vert >\varepsilon
\right)  \leq\frac{\delta}{\varepsilon^{2}}.
\]
The left side does not depend on $\delta$. Letting now $\delta\searrow0$ we
obtain that
\[
\int_{t}^{\tau}\left\langle Z_{r}^{\ast}D\varphi(Y_{r}^{n}),dW_{r}%
\right\rangle \rightarrow\int_{t}^{\tau}\left\langle Z_{r}^{\ast}%
D\varphi(Y_{r}),dW_{r}\right\rangle ,\quad\text{in probability.}%
\]
By (\ref{eq:S1}), (\ref{eq:conv}) and the above convergence, it follows%
\[
S_{n}^{1}\rightarrow S^{1}:=-\int_{t}^{\tau}\left\langle D\varphi(Y_{r}%
),f_{r}\right\rangle dr+\int_{t}^{\tau}\left\langle Z_{r}^{\ast}D\varphi
(Y_{r}),dW_{r}\right\rangle ,\quad\text{in probability.}%
\]
According to (\ref{eq:riemannA}), $S_{n}^{2}=\varphi(Y_{\tau})-\varphi
(Y_{t})-S_{n}^{1}$, so $S_{n}^{2}$ converges in probability to%
\[
A=\varphi(Y_{\tau})-\varphi(Y_{t})+\int_{t}^{\tau}\left\langle D\varphi
(Y_{r}),f_{r}\right\rangle dr-\int_{t}^{\tau}\left\langle Z_{r}^{\ast}%
D\varphi(Y_{r}),dW_{r}\right\rangle .
\]
Each $S_{n}^{2}$ is nonnegative, since $R\geq0$ by Lemma \ref{lem:R}-$(i)$. A
subsequence of $(S_{n}^{2})$ converges to $A$ almost surely, so $A\geq0$
a.s.$\smallskip$

We now take expectations. We have $\varphi(Y_{\tau})=\varphi(\xi)=0$ and, for
all $y\in H$, $D\varphi\left(  y\right)  =2(y-\Pi_{K}\left(  y\right)  ),$ so
that $\left\vert D\varphi\left(  y\right)  \right\vert =2\left\vert y-\Pi
_{K}\left(  y\right)  \right\vert =2d_{K}\left(  y\right)  .$ Moreover,%
\[
\mathbb{E}\left[  \sup_{r\in\left[  t,\tau\right]  }d_{K}^{2}\left(
Y_{r}\right)  \right]  \leq2\mathbb{E}\left[  \sup_{r\in\left[  t,\tau\right]
}\left\vert Y_{r}\right\vert ^{2}\right]  +2d_{K}^{2}\left(  0\right)
<\infty.
\]%
\[
\varphi(Y_{t})=\int_{t}^{\tau}2\left\langle Y_{r}-\Pi_{K}Y_{r},f_{r}%
\right\rangle dr-M-A,\quad\text{with}\quad M=\int_{t}^{\tau}\left\langle
Z_{r}^{\ast}D\varphi(Y_{r}),dW_{r}\right\rangle .
\]
By the Cauchy--Schwarz inequality,%
\[%
\begin{array}
[c]{ccl}%
\mathbb{E}\left[
%TCIMACRO{\dint _{t}^{\tau}}%
%BeginExpansion
{\displaystyle\int_{t}^{\tau}}
%EndExpansion
\left\vert \left\langle D\varphi(Y_{r}),f_{r}\right\rangle \right\vert
dr\right]  & \leq & 2\left(  \mathbb{E}\left[  \sup\limits_{r\in\left[
t,\tau\right]  }d_{K}^{2}(Y_{r})\right]  \right)  ^{1/2}\left(  \mathbb{E}%
\left[  \left(
%TCIMACRO{\dint _{t}^{\tau}}%
%BeginExpansion
{\displaystyle\int_{t}^{\tau}}
%EndExpansion
\left\vert f_{r}\right\vert dr\right)  ^{2}\right]  \right)  ^{1/2}<\infty.
\end{array}
\]
Similarly, since%
\[
\left\vert Z_{r}^{\ast}D\varphi(Y_{r})\right\vert \leq\left\vert
Z_{r}\right\vert _{L^{2}\left(  \Xi,H\right)  }\left\vert D\varphi
(Y_{r})\right\vert =2\left\vert Z_{r}\right\vert _{L^{2}\left(  \Xi,H\right)
}d_{K}\left(  Y_{r}\right)
\]
we obtain%
\[%
\begin{array}
[c]{ccl}%
\mathbb{E}\left[  \left(
%TCIMACRO{\dint _{t}^{\tau}}%
%BeginExpansion
{\displaystyle\int_{t}^{\tau}}
%EndExpansion
\left\vert Z_{r}^{\ast}D\varphi(Y_{r})\right\vert ^{2}dr\right)  ^{1/2}\right]
& \leq & 2\left(  \mathbb{E}\left[  \sup\limits_{r\in\lbrack t,\tau]}d_{K}%
^{2}(Y_{r})\right]  \right)  ^{1/2}\left(  \mathbb{E}\left[
%TCIMACRO{\dint _{t}^{\tau}}%
%BeginExpansion
{\displaystyle\int_{t}^{\tau}}
%EndExpansion
|Z_{r}|_{L_{2}(\Xi,H)}^{2}dr\right]  \right)  ^{1/2}<\infty.
\end{array}
\]
Let $M_{s}:=\int_{t}^{s}\left\langle Z_{r}^{\ast}D\varphi(Y_{r}),dW_{r}%
\right\rangle ,$ for $s\in\lbrack t,\tau]$, so that $M=M_{\tau}$. It is a
continuous local martingale. By the Burkholder--Davis--Gundy inequality with
exponent $1$ (see Revuz and Yor \cite[Chapter IV]{Revuz/Yor:99}), we get that
there exists a positive constant $C_{1}$ such that%
\[
\mathbb{E}\sup_{s\in\lbrack t,\tau]}\left\vert M_{s}\right\vert \leq
C_{1}\mathbb{E}\left[  \left(  \int_{t}^{\tau}\left\vert Z_{r}^{\ast}%
D\varphi(Y_{r})\right\vert ^{2}dr\right)  ^{1/2}\right]  <\infty.
\]
A local martingale dominated by an integrable random variable is a martingale,
so $\mathbb{E}M=\mathbb{E}M_{t}=0$.

The assumption holds at $(\omega,r,Y_{r},Z_{r})$ for a.e.\ $(\omega,r)$, since
it holds for all $(y,z)$ outside a null set of $(\omega,r)$. Therefore%
\[
\mathbb{E}\varphi(Y_{t})\leq2C\int_{t}^{\tau}\mathbb{E}\varphi(Y_{r})dr.
\]
The function $u(t)=\mathbb{E}\varphi(Y_{t})$ is bounded and continuous on
$[0,\tau]$, by dominated convergence. Gronwall's lemma, applied backward from
$u(\tau)=0$, gives $u\equiv0$. So $Y_{t}\in K$ a.s.\ for each $t$, and by
continuity, for all $t$ simultaneously.\hfill
\end{proof}

\begin{corollary}
\label{cor:zindep}Let $f=f(t,y)$ be independent of $z$.

$\left(  I\right)  $ If Assumptions (\ref{Assumptions on f}-$(\mathrm{A})$)
hold and $f(t,p)\in T_{K}(p),$ for $d\mathbb{P}\otimes dt$-a.e. $(\omega,t)$
and all $p\in K$, then $K$ is viable.

$\left(  II\right)  $ If Assumptions (\ref{Assumptions on f}-$(\mathrm{D})$)
hold, then $K$ is viable if and only if $f(t,p)\in T_{K}(p)$, for all
$t\in\lbrack0,T]$ and $p\in K$.
\end{corollary}

\begin{proof}
$\left(  I\right)  $ Let $y\in H$ and $p=\Pi_{K}y$. Then $y-p\in N_{K}(p)$ and
$f(t,p)\in T_{K}(p)=N_{K}(p)^{\circ}$, so $\langle y-p,f(t,p)\rangle\leq0$.
Hence%
\[
\left\langle y-p,f(t,y)\right\rangle \leq\left\langle y-p,f(t,p)\right\rangle
+L|y-p|^{2}\leq Ld_{K}^{2}(y),
\]
for the same $(\omega,t)$, and Theorem \ref{thm:A} applies.

$\left(  II\right)  $ Sufficiency follows from $(I)$, since $(\mathrm{D})$
implies $(\mathrm{A})$.

For necessity, let $K$ be viable. By Theorem \ref{thm:main}, the inequality
(\ref{eq:b}) holds. Take $p\in K$, $\nu\in N_{K}(p)$, $\lambda>0$, and
consider%
\[
y=p+\lambda\nu\quad\text{and}\quad z=0.
\]
Then $\Pi_{K}y=p$ and $\Gamma_{K}(y,0)=0$, so (\ref{eq:b}) gives
\[
2\lambda\left\langle \nu,f(t,p+\lambda\nu)\right\rangle \leq C\lambda^{2}%
|\nu|^{2}.
\]
Divide by $\lambda$ and let $\lambda\searrow0$. By the continuity of $f$ in
$y$, $\left\langle \nu,f(t,p)\right\rangle \leq0,$ for every $\nu\in N_{K}%
(p)$, that is, $f(t,p)\in N_{K}(p)^{\circ}=T_{K}(p).$\hfill
\end{proof}

\subsection{A boundary necessary condition\label{sec:B}}

Theorem \ref{thm:main} involves points outside $K$. For computations it is
useful to also have a condition on $\partial K$ only.

\begin{definition}
\label{def:kappa} Let $p\in K$.

\begin{enumerate}
\item $z\in L_{2}(\Xi,H)$ is \underline{second-order tangent} to $K$ at $p$ if
$\mathbb{E}_{\gamma}\left[  d_{K}^{2}(p+s\,zg)\right]  =o(s^{2}),$ as
$s\searrow0$. We write $z\in\mathcal{T}_{K}^{2}(p)$.

\item For $\nu\in N_{K}(p)$ and $z\in L_{2}(\Xi,H)$, \underline{the Gaussian
curvature functional} is defined as:%
\[
\kappa_{K}(p,\nu,z):=\liminf_{s\searrow0}\frac{1}{s^{2}}\mathbb{E}_{\gamma
}\left[  \left\langle \nu,p-\Pi_{K}(p+s\,zg)\right\rangle \right]  \in
\lbrack0,\infty].
\]

\end{enumerate}
\end{definition}

\begin{lemma}
\label{lem:T2} If $z\in\mathcal{T}_{K}^{2}(p)$, then $\operatorname{Range}%
z\subset\operatorname{lin}T_{K}(p)$.
\end{lemma}

\begin{proof}
We first study the first-order behavior of $d_{K}$\textit{.} Let $h\in H$ and
$s>0$. Since $d_{K}(p+sh)=\inf_{k\in K}\left\vert p+sh-k\right\vert $, we
have
\[
\frac{1}{s}d_{K}(p+sh)=d_{C_{s}}(h),\quad\text{where}\quad C_{s}=s^{-1}(K-p).
\]
Since $K$ is a convex set and $0\in K-p$, the sets $C_{s}$ increase as
$s\searrow0$, and the closure of their union is $\overline{\mathbb{R}%
_{+}(K-p)}=T_{K}(p)$. Consequently, $d_{C_{s}}(h)\searrow d_{T_{K}(p)}(h),$ as
$s\searrow0$. Moreover, $0\in C_{s}$, so $d_{C_{s}}(h)\leq\left\vert
h\right\vert $. Hence%
\[
s^{-1}d_{K}(p+sh)\searrow d_{T_{K}(p)}(h),\text{ as }s\searrow0,\quad
\quad\text{and}\quad\quad s^{-1}d_{K}(p+sh)\leq\left\vert h\right\vert .
\]

We consider now $h=zg$ in the above inequality and we obtain:%
\[
\left\{
\begin{array}
[c]{l}%
s^{-2}d_{K}^{2}(p+s\,zg)\leq|zg|^{2}\quad\text{and}\medskip\\
\mathbb{E}_{\gamma}\left[  |zg|^{2}\right]  =%
%TCIMACRO{\dsum \limits_{k=1}^{\infty}}%
%BeginExpansion
{\displaystyle\sum\limits_{k=1}^{\infty}}
%EndExpansion
|ze_{k}|^{2}=|z|_{L_{2}(\Xi,H)}^{2}<\infty.
\end{array}
\right.
\]
By the dominated convergence theorem and the assumption $z\in\mathcal{T}%
_{K}^{2}(p)$, it results%
\[
\mathbb{E}_{\gamma}\left[  d_{T_{K}(p)}^{2}(zg)\right]  =\lim_{s\searrow
0}s^{-2}\mathbb{E}_{\gamma}\left[  d_{K}^{2}(p+s\,zg)\right]  =0.
\]
Consequently, $d_{T_{K}(p)}(zg)=0,$ $\gamma$-a.s., and, since $T_{K}(p)$ is
closed, $zg\in T_{K}(p),$ $\gamma$-a.s.$\smallskip$

In order to conclude the proof we have to show that\textit{ }$\mathrm{Range}%
\,z$\textit{\ }is included in the support of\textit{ }$zg$\textit{.} Let
$h=z\xi,$ with $\xi\in\Xi$, and take an arbitrary $\varepsilon>0$. We show
that $\gamma(\left\vert zg-h\right\vert <\varepsilon)>0$. Let us write, for
any $k\in\mathbb{N},$ $\xi_{k}:=\langle\xi,e_{k}\rangle$ and, for $N\geq1$, we
obtain%
\[
\left\{
\begin{array}
[c]{l}%
zg-h:=U_{N}+V_{N}-w_{N},\quad\text{where}\medskip\\
U_{N}:=%
%TCIMACRO{\dsum \limits_{k\leq N}}%
%BeginExpansion
{\displaystyle\sum\limits_{k\leq N}}
%EndExpansion
(g_{k}-\xi_{k})\,ze_{k},\quad V_{N}:=%
%TCIMACRO{\dsum \limits_{k>N}}%
%BeginExpansion
{\displaystyle\sum\limits_{k>N}}
%EndExpansion
g_{k}\,ze_{k},\quad w_{N}:=%
%TCIMACRO{\dsum \limits_{k>N}}%
%BeginExpansion
{\displaystyle\sum\limits_{k>N}}
%EndExpansion
\xi_{k}\,ze_{k}.
\end{array}
\right.
\]
Since $z$ is a Hilbert--Schmidt operator,%
\[
\left\vert w_{N}\right\vert \leq\left(
%TCIMACRO{\dsum \limits_{k>N}}%
%BeginExpansion
{\displaystyle\sum\limits_{k>N}}
%EndExpansion
\xi_{k}^{2}\right)  ^{1/2}\left(
%TCIMACRO{\dsum \limits_{k>N}}%
%BeginExpansion
{\displaystyle\sum\limits_{k>N}}
%EndExpansion
|ze_{k}|^{2}\right)  ^{1/2}\rightarrow0\quad\text{and}\quad\mathbb{E}_{\gamma
}\left\vert V_{N}\right\vert ^{2}=%
%TCIMACRO{\dsum \limits_{k>N}}%
%BeginExpansion
{\displaystyle\sum\limits_{k>N}}
%EndExpansion
|ze_{k}|^{2}\rightarrow0.
\]
Fix now $N\in\mathbb{N}$ satisfying $\left\vert w_{N}\right\vert
<\varepsilon/3$ and $\mathbb{E}_{\gamma}\left[  \left\vert V_{N}\right\vert
^{2}\right]  <\varepsilon^{2}/18$. Then, by Chebyshev's inequality,
$\gamma(\left\vert V_{N}\right\vert <\varepsilon/3)\geq1/2$. The vector
$(g_{1},\ldots,g_{N})$ has an everywhere positive density on $\mathbb{R}^{N}$,
and $\left\vert U_{N}\right\vert \leq\sum_{k\leq N}\left\vert g_{k}-\xi
_{k}\right\vert \left\vert ze_{k}\right\vert $. As consequence, $\gamma
(\left\vert U_{N}\right\vert <\varepsilon/3)>0$. Since $U_{N}$ and $V_{N}$ are
independent, we obtain%
\[
\gamma(\left\vert zg-h\right\vert <\varepsilon)\geq\gamma(\left\vert
U_{N}\right\vert <\varepsilon/3)\,\gamma(\left\vert V_{N}\right\vert
<\varepsilon/3)>0.
\]
In conclusion, let $h\in\mathrm{Range}\,z$. If $h\notin T_{K}(p)$, then, since
$T_{K}(p)$ is closed, there exists $\varepsilon>0$ such that $B(h,\varepsilon
)\cap T_{K}(p)=\emptyset$. Moreover, $zg\in B(h,\varepsilon)$ with positive
probability, which contradicts $zg\in T_{K}(p)$\textit{\ a.s.} Therefore,
$\mathrm{Range}\,z\subset T_{K}(p)$. Since $\mathrm{Range}\,z$ is a linear
subspace, $-\mathrm{Range}\,z=\mathrm{Range}\,z\subset T_{K}(p)$ as well.
Consequently,
\[
\mathrm{Range}\,z\subset T_{K}(p)\cap(-T_{K}(p))=\mathrm{lin}\,T_{K}(p).
\]
The proof of Lemma \ref{lem:T2} is now complete.\hfill\medskip
\end{proof}

Recall that, for $p\in K$, $\nu\in N_{K}(p)$ and $z\in L_{2}(\Xi,H)$,
\[
\kappa_{K}(p,\nu,z)=\liminf_{s\searrow0}s^{-2}\mathbb{E}_{\gamma}\left[
\left\langle \nu,p-\Pi_{K}(p+s\,zg)\right\rangle \right]  \in\lbrack
0,\infty],
\]
and that $z\in\mathcal{T}_{K}^{2}(p)$ means $\mathbb{E}_{\gamma}\left[
d_{K}^{2}(p+s\,zg)\right]  =o(s^{2})$ as $s\searrow0$. The integrand in the
definition of $\kappa_{K}$ is nonnegative, since $\Pi_{K}(p+s\,zg)\in K$ and
$\nu\in N_{K}(p)$.

\begin{theorem}
\label{thm:B} Let Assumptions (\ref{Assumptions on f}-$(\mathrm{D})$) hold. If
$K$ is viable, then for all $\tau\in(0,T]$, $p\in K$, $\nu\in N_{K}(p)$ and
$z\in\mathcal{T}_{K}^{2}(p)$, we have%
\[
\left\langle \nu,f(\tau,p,z)\right\rangle \leq\kappa_{K}(p,\nu,z).
\]

\end{theorem}

\begin{proof}
Fix $\tau$, $p$, $\nu$, $z$ and $0<h\leq\min(\tau,1)$. Let
\[
\Delta W:=W_{\tau}-W_{\tau-h},\quad\quad\eta_{h}:=p+z\Delta W\quad
\quad\text{and}\quad\xi_{h}:=\Pi_{K}(\eta_{h}).
\]
Since $\Pi_{K}$ is $1$-Lipschitz and $\Pi_{K}p=p$, we have $\left\vert \xi
_{h}\right\vert \leq\left\vert p\right\vert +\left\vert z\Delta W\right\vert
$, so $\xi_{h}\in L^{2}(\Omega,\mathcal{F}_{\tau},\mathbb{P},H)$, and $\xi
_{h}$ takes values in $K$. Let $(Y,Z)$ be the solution of the BSDE on
$[0,\tau]$ with terminal value $\xi_{h}$.$\smallskip$

By the viability of $K$, $Y_{\tau-h}\in K$ a.s. Since $K$ is closed and convex
and $Y_{\tau-h}$ is Bochner integrable, $\mathbb{E}Y_{\tau-h}\in K$. Indeed,
if we suppose otherwise, the strict separation theorem gives $\ell\in H$ and
$c\in\mathbb{R}$ such that
\[
\left\{
\begin{array}
[c]{l}%
\left\langle \ell,\mathbb{E}\left[  Y_{\tau-h}\right]  \right\rangle
>c\geq\left\langle \ell,k\right\rangle ,\quad\text{for all}\quad k\in
K,\medskip\\
\text{while}\quad\left\langle \ell,\mathbb{E}\left[  Y_{\tau-h}\right]
\right\rangle =\mathbb{E}\left[  \left\langle \ell,Y_{\tau-h}\right\rangle
\right]  \leq c.
\end{array}
\right.
\]
Since $\nu\in N_{K}(p)$, we get $\left\langle \nu,\mathbb{E}\left[  Y_{\tau
-h}\right]  -p\right\rangle \leq0$. Taking expectations in the equation at
time $\tau-h$, the stochastic integral has mean zero because $\mathbb{E}%
\left[  \int_{\tau-h}^{\tau}|Z_{r}|^{2}dr\right]  <\infty$, so
\[
\mathbb{E}\left[  Y_{\tau-h}\right]  =\mathbb{E}\left[  \xi_{h}\right]
+\mathbb{E}\left[  \int_{\tau-h}^{\tau}f(r,Y_{r},Z_{r})\,dr\right]  .
\]
Therefore
\begin{equation}
\mathbb{E}\left[  \int_{\tau-h}^{\tau}\left\langle \nu,f(r,Y_{r}%
,Z_{r})\right\rangle dr\right]  \leq\mathbb{E}\left[  \left\langle \nu
,p-\xi_{h}\right\rangle \right]  . \label{first estimates}%
\end{equation}

We now express the right hand side of (\ref{first estimates}) through the
Gaussian vector $zg$. We first have that%
\[
z\Delta W=\int_{\tau-h}^{\tau}z\,dW_{r}=\sum_{k=1}^{\infty}(\beta_{k}%
(\tau)-\beta_{k}(\tau-h))ze_{k},
\]
with $\beta_{k}=\langle W,e_{k}\rangle$ independent real Brownian motions and
the series converging in $L^{2}(\Omega,H)$. The random variables $\zeta
_{k}:=h^{-1/2}\left(  \beta_{k}(\tau)-\beta_{k}(\tau-h)\right)  $ are
independent standard Gaussian variables, so the sequence $(\zeta_{k})_{k}$ has
law $\gamma$ on $\mathbb{R}^{\mathbb{N}}$. The partial sums $\sqrt{h}%
\sum_{k\leq N}\zeta_{k}\,ze_{k}$ and $\sqrt{h}\sum_{k\leq N}g_{k}\,ze_{k}$ are
the same Borel function of sequences with the same law, and both converge in
$L^{2}$. Hence $z\Delta W\overset{Law}{=}\sqrt{h}\,zg$, and%
\begin{equation}
\mathbb{E}\left[  \left\langle \nu,p-\xi_{h}\right\rangle \right]
=\mathbb{E}_{\gamma}\left[  \left\langle \nu,p-\Pi_{K}(p+\sqrt{h}%
\,zg)\right\rangle \right]  ,\quad\text{and}\quad\mathbb{E}\left[  d_{K}%
^{2}(\eta_{h})\right]  =\mathbb{E}_{\gamma}\left[  d_{K}^{2}(p+\sqrt
{h}\,zg)\right]  . \label{Gaussian quantity}%
\end{equation}

We compare with the "frozen solution": for any $r\in\lbrack\tau-h,\tau],$ let
$\hat{Y}_{r}:=p+z(W_{r}-W_{\tau-h})$ and $\hat{Z}_{r}:=z$. The pair $(\hat
{Y},\hat{Z})$ solves the BSDE on $[\tau-h,\tau],$ with driver $0$ and terminal
value $\eta_{h}$. The a priori estimate (\ref{eq:apriori}), applied on the
time interval $[\tau-h,\tau],$ with data $(\xi_{h},f)$ and $(\eta_{h},0)$,
gives the existence of a positive constant $C$ such that%
\[
\mathbb{E}\left[  \sup_{r\in\lbrack\tau-h,\tau]}\left\vert Y_{r}-\hat{Y}%
_{r}\right\vert ^{2}\right]  +\mathbb{E}\left[  \int_{\tau-h}^{\tau}%
|Z_{r}-z|^{2}dr\right]  \leq C\left(  \mathbb{E}|\xi_{h}-\eta_{h}%
|^{2}+\mathbb{E}\left[  \left(  \int_{\tau-h}^{\tau}\left\vert f(r,\hat{Y}%
_{r},z)\right\vert \,dr\right)  ^{2}\right]  \right)  .
\]
Since $\left\vert \xi_{h}-\eta_{h}\right\vert =d_{K}(\eta_{h})$, by
(\ref{Gaussian quantity}) and the assumption $z\in\mathcal{T}_{K}^{2}(p),$
with $s=\sqrt{h}$, we have $\mathbb{E}\left\vert \xi_{h}-\eta_{h}\right\vert
^{2}=o(h)$. Next, $\left\vert f(r,\hat{Y}_{r},z)\right\vert \leq
c_{0}+L\left\vert \hat{Y}_{r}\right\vert +L\left\vert z\right\vert $, and by
Doob's inequality we obtain%
\[
\mathbb{E}\left[  \sup_{r\in\lbrack\tau-h,\tau]}\left\vert z(W_{r}-W_{\tau
-h})\right\vert ^{2}\right]  \leq4h\left\vert z\right\vert ^{2}.
\]
Since $h\leq1$, the second term is at most $Ch^{2}(1+|p|+|z|)^{2}$. Therefore,%
\begin{equation}
\mathbb{E}\left[  \sup_{r\in\lbrack\tau-h,\tau]}\left\vert Y_{r}-\hat{Y}%
_{r}\right\vert ^{2}\right]  +\mathbb{E}\left[  \int_{\tau-h}^{\tau}%
|Z_{r}-z|^{2}dr\right]  =o(h). \label{order h estimate}%
\end{equation}

For $r\in\lbrack\tau-h,\tau]$, the assumption on $f$ gives%
\[
\left\vert f(r,Y_{r},Z_{r})-f(\tau,p,z)\right\vert \leq\omega(\tau
-r)(1+|p|+|z|)+L\left\vert Y_{r}-\hat{Y}_{r}\right\vert +L\left\vert \hat
{Y}_{r}-p\right\vert +L|Z_{r}-z|.
\]
With $\omega$ nondecreasing, $\mathbb{E}\left\vert \hat{Y}_{r}-p\right\vert
\leq\sqrt{h}|z|$ and the Cauchy--Schwarz inequality leads to%
\begin{align*}
\mathbb{E}\left[  \int_{\tau-h}^{\tau}\left\vert f(r,Y_{r},Z_{r}%
)-f(\tau,p,z)\right\vert dr\right]   &  \leq h\omega(h)(1+|p|+|z|)+Lh\left(
\mathbb{E}\left[  \sup_{r\in\left[  \tau-h,\tau\right]  }|Y_{r}-\hat{Y}%
_{r}|^{2}\right]  \right)  ^{1/2}\\
&  +Lh^{3/2}|z|+L\sqrt{h}\left(  \mathbb{E}\left[
%TCIMACRO{\dint _{\tau-h}^{\tau}}%
%BeginExpansion
{\displaystyle\int_{\tau-h}^{\tau}}
%EndExpansion
|Z_{r}-z|^{2}dr\right]  \right)  ^{1/2}.
\end{align*}
According to (\ref{order h estimate}), every term on the right hand side is of
$o(h)$. Therefore%
\begin{equation}
\mathbb{E}\left[  \int_{\tau-h}^{\tau}\left\langle \nu,f(r,Y_{r}%
,Z_{r})\right\rangle dr\right]  =h\left\langle \nu,f(\tau,p,z)\right\rangle
+o(h). \label{estimate on the drift part}%
\end{equation}

In conclusion, using (\ref{first estimates}), (\ref{Gaussian quantity}) and
(\ref{estimate on the drift part}), we get%
\[
\left\langle \nu,f(\tau,p,z)\right\rangle +o(1)\leq h^{-1}\mathbb{E}_{\gamma
}\left[  \left\langle \nu,p-\Pi_{K}(p+\sqrt{h}\,zg)\right\rangle \right]  .
\]
Take now the lower limit, as $h\searrow0$. Since $s^{-2}=h^{-1}$, the lower
limit of the right side is $\kappa_{K}(p,\nu,z)$.\hfill
\end{proof}

\subsection{Smooth convex sets: the boundary condition
suffices\label{sec:finite}}

In this section $K\subset H$ is nonempty closed and convex, with a $C^{2}$
boundary in the following sense. Let $b$ be the signed distance to $\partial
K$, positive outside $K$. We impose the following condition.

\begin{condition}
\label{ass:smooth} Suppose that there exists $r>0$ such that $b$ is twice
Fr\'{e}chet differentiable on $\{\left\vert b\right\vert <2r\}$, with $D^{2}b$
bounded and uniformly continuous on bounded subsets of this tube.
\end{condition}

For $p\in\partial K$ let $n(p)=Db(p)$ be the outer unit normal, $T_{p}%
=n(p)^{\perp}$, and $S_{p}=D^{2}b(p)$. By Lemma \ref{lem:smoothPi} below,
$S_{p}$ maps $T_{p}$ into itself and $S_{p}\geq0$. No bound on $S_{p}$ from
below or from above, uniform in $p$, is assumed, as we see also in the
following Remark.

\begin{remark}
If we compare to the finite dimensional case, let $H=\mathbb{R}^{m}$ and let
$K$ be bounded, with nonempty interior and having a $C^{2}$ boundary in the
usual sense. Then $\partial K$ is a compact $C^{2}$ hypersurface, and the
signed distance $b$ is of class $C^{2}$ in a neighborhood of $\partial K$,
according to Krantz, Parks \cite{Krantz/Parks:81}, or Foote \cite{Foote:84}.
By compactness, this neighbourhood contains a tube $\{\left\vert b\right\vert
<2r\}$ of uniform width, and $D^{2}b$ is bounded and uniformly continuous on
it. Hence Condition \ref{ass:smooth} is a consequence of the classical notion
of a $C^{2}$ boundary, and it is not an additional hypothesis.

In an infinite-dimensional Hilbert space the situation is different, for at
least three reasons.

First, the nonempty interior. Condition \ref{ass:smooth} forces $\mathrm{int}%
\,K\neq\emptyset$. Indeed, if $\mathrm{int}\,K=\emptyset$, then $\partial K=K$
and the signed distance reduces to $b=d_{K}\geq0$ on $H$. Every $p\in K$ is
then a minimum point of $b$, and since $b$ is differentiable on the tube,
$Db(p)=0$. This contradicts $\left\vert Db\right\vert =1$ on the tube, which
is proved in Step 1 of the proof of Lemma \ref{lem:smoothPi} without using
$\mathrm{int}\,K$. In finite dimension this is a mild restriction. In $H$ it
excludes many natural convex sets, such as the positive cone $L_{+}^{2}$, the
positive cones of $L^{p}$ spaces, compact convex sets and proper closed
subspaces. For this reason $L_{+}^{2}$ is treated separately in Section
\ref{sec:cone}.

Secondly,\textit{ the boundary is not compact.} Bounded subsets of $H$ are not
compact. If $K$ is bounded and $y_{0}\in\mathrm{int}\,K$, the radial
projection from $y_{0}$ is a homeomorphism of $\partial K$ onto the unit
sphere of $H$, so $\partial K$ is not compact. Even if $b$ is of class $C^{2}$
in a neighbourhood of each point of $\partial K$, the width of these
neighbourhoods may tend to zero along $\partial K$, and the compactness
argument which produces a tube of uniform width in $\mathbb{R}^{m}$ is not
available. The uniform width $2r$ is therefore part of the assumption. In
finite dimensions it follows from compactness.

For the same reason, the boundedness and uniform continuity of $D^{2}b$ on
bounded subsets of the tube do not follow from the continuity of $D^{2}b$, and
they are assumed. No bound on the shape operator $S_{p}=D^{2}b(p)$ that is
uniform on the whole of $\partial K$ is required. The local part of the
finite-dimensional theory does carry over. What is lost is the passage from
local to uniform statements, which in finite dimension relies on compactness.
Half-spaces and balls of radius $R>2r$ satisfy Condition~\ref{ass:smooth}.
\end{remark}

\begin{lemma}
\label{lem:smoothPi}The projection operator $\Pi_{K}$ is $C^{1}$ on
$H\setminus K$. For $y\notin K$, with $p:=\Pi_{K}y$, $d:=d_{K}(y)$,
$\nu:=n(p)$,
\[
D\Pi_{K}(y)=B_{y}:=(I+dS_{p})^{-1}P_{\nu}\quad\quad\text{and}\quad\quad
\dfrac{1}{2}D^{2}\varphi(y)=I-B_{y}.
\]
Consequently $\Gamma_{K}(y,z)=\operatorname{Tr}\left(  (I-B_{y})zz^{\ast
}\right)  $.
\end{lemma}

\begin{proof}
For clarity, we divide the proof into four steps.

\textit{Step 1 (the boundary structure). }We first show $\left\vert
Db\right\vert =1$ on the tube $\{\left\vert b\right\vert <2r\}$. Let $y$ be in
the tube, with $b(y)\neq0$, and let
\[
E=\left\{
\begin{array}
[c]{cl}%
K & ,\quad b(y)>0,\medskip\\
\overline{H\setminus K} & ,\quad b(y)<0,
\end{array}
\right.
\]
so that $\left\vert b\right\vert =d_{E}$ near $y$. Since $d_{E}$ is
$1$-Lipschitz, $\left\vert Db(y)\right\vert \leq1$. For the reverse
inequality, let $\varepsilon\in(0,d_{E}(y))$ and choose $q\in E$ with
$\left\vert y-q\right\vert \leq d_{E}(y)+\varepsilon^{2}$. With the unit
vector $e=\left(  q-y\right)  /\left\vert q-y\right\vert $,
\[
d_{E}(y+\varepsilon e)\leq\left\vert q-y-\varepsilon e\right\vert =\left\vert
q-y\right\vert -\varepsilon\leq d_{E}(y)-\varepsilon+\varepsilon^{2}.
\]
Since $\left\vert b\right\vert =d_{E}$ is differentiable at $y$,
\[
d_{E}(y+\varepsilon e)\geq d_{E}(y)-\varepsilon|Dd_{E}(y)|+o(\varepsilon
),\quad\text{uniformly in the unit vector }e.
\]
Comparing, $\left\vert Dd_{E}(y)\right\vert \geq1-\varepsilon-o(1)$, and
letting $\varepsilon\searrow0$ gives $\left\vert Db(y)\right\vert =\left\vert
Dd_{E}(y)\right\vert \geq1$. Every $p\in\partial K$ is a limit of points of
the tube with $b\neq0$, so $\left\vert Db\right\vert =1$ on the whole tube, by
continuity of $Db$. In particular $Db\neq0$ on $\partial K=\{b=0\}$. By the
implicit function theorem in Hilbert spaces, $\partial K=\{b=0\}$ is a $C^{2}$
hypersurface with its tangent space $T_{p}=n(p)^{\perp}$. The map
$n=Db|_{\partial K}$ is $C^{1}$, with derivative $u\mapsto S_{p}u$ on $T_{p}$.
Differentiating $|Db|^{2}=1$ gives $S_{p}n(p)=0$, and since $S_{p}$ is
self-adjoint it maps $T_{p}$ into itself.$\smallskip$

\textit{Step 2 (normal cones and }$S_{p}\geq0$\textit{).} Since
\[
K=\{b\leq0\}\quad\quad\text{and}\quad\quad b(p+su)=s\left\langle
n(p),u\right\rangle +o(s),
\]
we have%
\[
T_{K}(p)=\{u:\langle n(p),u\rangle\leq0\}.
\]
Indeed, if $u=\lambda\left(  k-p\right)  ,$ with $k\in K$ and $\lambda>0$,
then $p+tu\in K,$ for $t\in\left[  0,1/\lambda\right]  $ by convexity.
Therefore,%
\[
0\geq b\left(  p+tu\right)  =t\left\langle n\left(  p\right)  ,u\right\rangle
+o(t),\quad\text{as}\quad t\searrow0,
\]
and $\left\langle n\left(  p\right)  ,u\right\rangle \leq0$. This inequality
passes to the closure, so $T_{K}(p)\subset\{u:\left\langle n(p),u\right\rangle
\leq0\}$.

Conversely, if $\left\langle n(p),u\right\rangle <0$, then $b(p+su)<0$ for
small $s>0$, so $p+su\in K$ and $u\in\mathbb{R}_{+}(K-p)$. Taking closures,
$\{u:\langle n(p),u\rangle\leq0\}\subset T_{K}(p)$. Hence $N_{K}%
(p)=T_{K}(p)^{\circ}=\mathbb{R}_{+}n(p)$. By the variational characterization
of the projection, $p+\varepsilon n(p)$ projects onto $p$ for every
$\varepsilon>0$, so $b(p+\varepsilon n(p))=\varepsilon$. For convex $K$,
$d_{K}$ is convex on $H$, and $b=d_{K}$ on $\{0<b<2r\}$, so $D^{2}b\geq0$
there. Letting $\varepsilon\searrow0$ in $D^{2}b(p+\varepsilon n(p))\geq0$
leads to $S_{p}\geq0$.$\smallskip$

\textit{Step 3 (normal coordinates). }Let $M:=\partial K\times\left(
0,\infty\right)  ,$ a $C^{1}$ Banach manifold, and define%
\[
\Phi\left(  p,d\right)  :=p+d\,n\left(  p\right)  ,\quad\quad\text{a }%
C^{1}\text{ map into }H\text{.}%
\]
For $\left(  p,d\right)  \in M,$ $y=\Phi\left(  p,d\right)  $ satisfies
$y-p\in N_{K}(p)$, so $p=\Pi_{K}y$ as in Step 2, and $d=\left\vert
y-p\right\vert =d_{K}(y)>0$.

Conversely, for $y\notin K$, $p=\Pi_{K}y\in\partial K$ and $y-p\in
N_{K}(p)=\mathbb{R}_{+}n(p)$, so $y=\Phi(p,d_{K}(y))$. Hence $\Phi$ is a
bijection of $M$ onto $H\setminus K$, with inverse $y\mapsto(\Pi_{K}%
y,d_{K}(y))$.$\smallskip$

\textit{Step 4 (inverse function theorem).} The derivative of $\Phi$ at
$(p,d)$ is $(u,\delta)\mapsto(I+dS_{p})u+\delta\,n(p)$, for $u\in T_{p}$ and
$\delta\in\mathbb{R}$. Since $S_{p}\geq0$ is bounded and self-adjoint on
$T_{p}$, $I+dS_{p}$ is invertible on $T_{p}$ with $\Vert(I+dS_{p})^{-1}%
\Vert\leq1$. As $(I+dS_{p})u\in T_{p}\perp n(p)$, the derivative is an
isomorphism, with inverse%
\[
h\mapsto\left(  \left(  I+dS_{p}\right)  ^{-1}P_{\nu}h,\left\langle
n(p),h\right\rangle \right)  .
\]
By the inverse function theorem, $\Phi$ is a local $C^{1}$ diffeomorphism.
Since it is a bijection, its global inverse coincides locally with the local
inverses and it is therefore of class $C^{1}$. So $\Pi_{K}$ is of class
$C^{1}$ on $H\setminus K$, and $D\Pi_{K}(y)$ is the first component of
$D\Phi(p,d)^{-1}$, namely $(I+dS_{p})^{-1}P_{\nu}$.$\smallskip$

Finally, since $D\varphi=2(I-\Pi_{K})$, it follows that $\varphi$ is of
$C^{2}$-class on the open set $H\setminus K$, with $\frac{1}{2}D^{2}%
\varphi=I-D\Pi_{K}$ continuous. Remark \ref{rem:Gamma}-$\left(  I\right)  $
gives
\[
\Gamma_{K}(y,z)=\frac{1}{2}\operatorname{Tr}\left(  D^{2}\varphi(y)zz^{\ast
}\right)  =\operatorname{Tr}\left(  \left(  I-B_{y}\right)  zz^{\ast}\right)
,
\]
and the proof is now complete.\hfill\medskip
\end{proof}

The following lemma identifies, for convex sets with $C^{2}$ boundary, the two
abstract objects of Section~\ref{sec:B}. The admissible noises $\mathcal{T}%
_{K}^{2}(p)$ are exactly the tangential ones, so the inclusion of Lemma
\ref{lem:T2} is an equality, and the Gaussian curvature functional $\kappa
_{K}$ reduces to the classical second-order term $\frac{1}{2}\operatorname{Tr}%
(S_{p}zz^{\ast})$ given by the shape operator. This justifies the name of
$\kappa_{K}$ and makes the boundary necessary condition of Theorem \ref{thm:B}
explicit. It yields the necessity part of Theorem \ref{thm:smooth}, the
condition $\left\langle n(p),f(t,p,z)\right\rangle \leq|z|^{2}/(2R)$ for balls.

\begin{lemma}
\label{lem:smoothkappa} For $p\in\partial K$, $\mathcal{T}_{K}^{2}%
(p)=\{z:z^{\ast}n(p)=0\}$, and for such $z$,%
\[
\kappa_{K}(p,n(p),z)=\dfrac{1}{2}\operatorname{Tr}(S_{p}zz^{\ast}).
\]

\end{lemma}

\begin{proof}
Here $T_{K}(p)=\{u:\left\langle n(p),u\right\rangle \leq0\}$, so
$\mathrm{lin}\,T_{K}(p)=T_{p}$. Since $\left\langle n(p),z\xi\right\rangle
=\left\langle z^{\ast}n(p),\xi\right\rangle ,$ for $\xi\in\Xi$, the condition
$\mathrm{Range}\,z\subset T_{p}$ is equivalent to $z^{\ast}n(p)=0$. Hence
$\mathcal{T}_{K}^{2}(p)\subset\{z:z^{\ast}n(p)=0\},$ according to Lemma
\ref{lem:T2}.

Let $h\in T_{p}$ and $y_{s}=p+sh$. Taylor's formula for $b$ at $p$, with
$b(p)=0$, $Db(p)=n(p)$ and $\langle n(p),h\rangle=0$, gives $b(y_{s}%
)=\frac{s^{2}}{2}\langle S_{p}h,h\rangle+o(s^{2})$ as $s\searrow0$. Since
$d_{K}=b^{+}$ on the tube and $\langle S_{p}h,h\rangle\geq0$,%
\[
d_{K}(y_{s})=\frac{s^{2}}{2}\left\langle S_{p}h,h\right\rangle +o(s^{2}).
\]
Moreover, for $s\left\vert h\right\vert \leq r,$ the segment $[p,y_{s}]$ lies
in the tube, since $b$ is $1$-Lipschitz, and $D^{2}b$ is bounded on this
bounded set, so $d_{K}(y_{s})\leq Cs^{2}|h|^{2}$, with $C=C(p,r)$. Also
$d_{K}(y_{s})\leq s\left\vert h\right\vert ,$ for all $s$, since $p\in K$, so,
for $s\left\vert h\right\vert >r$ we get $s^{-2}d_{K}(y_{s})\leq
|h|/s<|h|^{2}/r$. Hence, with $C^{\prime}=\max(C,1/r)$,%
\[
s^{-2}d_{K}(y_{s})\leq C^{\prime}|h|^{2},\quad\text{for all }s>0.
\]

Now let $z^{\ast}n(p)=0$. Then $ze_{k}\in T_{p},$ for every $k$, and since
$T_{p}$ is closed, $zg\in T_{p},$ $\gamma$-a.s. Applying the bound with
$h=zg$,
\[
\mathbb{E}_{\gamma}\left[  d_{K}^{2}(p+s\,zg)\right]  \leq C^{\prime2}%
s^{4}\mathbb{E}_{\gamma}\left[  |zg|^{4}\right]  =O(s^{4}),
\]
since Gaussian vectors have finite moments of all orders. Thus $z\in
\mathcal{T}_{K}^{2}(p)$, which proves the first claim.$\smallskip$

Next, let $y_{s}=p+s\,zg$. If $y_{s}\notin K$, then%
\[
y_{s}-\Pi_{K}y_{s}\in N_{K}(\Pi_{K}y_{s})=\mathbb{R}_{+}n(\Pi_{K}y_{s}),
\]
so $y_{s}-\Pi_{K}y_{s}=d_{K}(y_{s})n(\Pi_{K}y_{s})$. If $y_{s}\in K$, both
$y_{s}-\Pi_{K}y_{s}$ and $d_{K}(y_{s})$ vanish. Since $\left\langle
n(p),y_{s}-p\right\rangle =s\left\langle n(p),zg\right\rangle =0$,
\[
\left\langle n(p),p-\Pi_{K}y_{s}\right\rangle =\left\langle n(p),y_{s}-\Pi
_{K}y_{s}\right\rangle =d_{K}(y_{s})\left(  1+o(1)\right)  ,
\]
because $\Pi_{K}$ is continuous, $n$ is continuous on $\partial K$, and
$\left\langle n(p),n(\Pi_{K}y_{s})\right\rangle \rightarrow1$ as $s\searrow0$.
Therefore, $\gamma$-a.s.,
\[
s^{-2}\left\langle n(p),p-\Pi_{K}(p+s\,zg)\right\rangle \rightarrow\frac{1}%
{2}\left\langle S_{p}zg,zg\right\rangle \quad\text{as }s\searrow0.
\]
Moreover
\[
0\leq s^{-2}\left\langle n(p),p-\Pi_{K}(p+s\,zg)\right\rangle \leq s^{-2}%
d_{K}(p+s\,zg)\leq C^{\prime}|zg|^{2},
\]
which is $\gamma$-integrable. By dominated convergence theorem, the lower
limit in the definition of $\kappa_{K}$ is a limit, and
\[
\kappa_{K}(p,n(p),z)=\frac{1}{2}\mathbb{E}_{\gamma}\left[  \langle
S_{p}zg,zg\rangle\right]  =\frac{1}{2}\sum_{k=1}^{\infty}\langle S_{p}%
ze_{k},ze_{k}\rangle=\frac{1}{2}\operatorname{Tr}(S_{p}zz^{\ast}).
\]
The proof is now complete.\hfill\medskip
\end{proof}

By Theorem \ref{thm:B} and Lemma \ref{lem:smoothkappa}, every viable convex
set with $C^{2}$ boundary satisfies the boundary condition $\left\langle
n(p),f(t,p,z)\right\rangle \leq\frac{1}{2}\operatorname{Tr}(S_{p}zz^{\ast}),$
for tangential $z$. This condition involves only the points of $\partial K$
and the noises that do not push across the boundary, whereas the
characterization of Theorem \ref{thm:main} requires an inequality at every
point $y\notin K$ and for every $z$. It is therefore natural to ask whether
the boundary condition alone is also sufficient. The next theorem shows that
this is the case for convex sets with $C^{2}$ boundary, with no bound on the
curvature that is uniform on $\partial K$, and with a constant $C$ that does
not depend on the geometry of $K$.

\begin{theorem}
\label{thm:smooth} Let Assumptions (\ref{Assumptions on f}-$(\mathrm{D})$) and
Condition \ref{ass:smooth} hold. Then $K$ is viable if and only if
\begin{equation}
\left\langle n(p),f(t,p,z)\right\rangle \leq\dfrac{1}{2}\operatorname{Tr}%
\left(  S_{p}zz^{\ast}\right)  ,\quad\text{for all }t,\ p\in\partial K,\ z\in
L_{2}(\Xi,H),\text{ with }z^{\ast}n(p)=0. \label{eq:BCsmooth}%
\end{equation}
In that case (\ref{eq:b}) holds with $C=2L+L^{2}$.
\end{theorem}

\begin{proof}
\textit{Necessity.} Let $K$ be viable, $p\in\partial K$ and $z\in L_{2}%
(\Xi,H),$ with $z^{\ast}n(p)=0$. According to Lemma \ref{lem:smoothkappa},
$z\in\mathcal{T}_{K}^{2}(p)$ and $\kappa_{K}(p,n(p),z)=\frac{1}{2}%
\operatorname{Tr}(S_{p}zz^{\ast})$. Applying Theorem \ref{thm:B}, with
$\nu=n(p)\in N_{K}(p)$, gives (\ref{eq:BCsmooth}), for every $t\in(0,T]$. The
case $t=0$ follows by letting $t\searrow0$, since $f$ is continuous in
$t$.\medskip

\textit{Sufficiency.} Assume (\ref{eq:BCsmooth}) is valid. We have to verify
condition (\ref{eq:b}) of Theorem \ref{thm:main}, with $C=2L+L^{2}$. For $y\in
K$ it is trivial, since its left side vanishes and $\Gamma_{K}\geq
0$.$\smallskip$

Consider now $y\notin K$, and set%
\[
p:=\Pi_{K}y,\quad d:=d_{K}(y),\quad\nu:=n(p)\quad\text{and}\quad
B=B_{y}:=(I+dS_{p})^{-1}P_{\nu},
\]
as in Lemma \ref{lem:smoothPi}. Then $y-p=d\nu$, so we have%
\[
2\left\langle y-\Pi_{K}y,f(t,y,z)\right\rangle =2d\left\langle \nu
,f(t,y,z)\right\rangle .
\]

We first collect some properties of $B$. First, since $S_{p}$ is self-adjoint,
$S_{p}\nu=0$ and $S_{p}T_{p}\subset T_{p}$, the operator $S_{p}$ commutes with
$P_{\nu}$. Hence $(I+dS_{p})^{-1}$ commutes with $P_{\nu}$, so $B$ is
self-adjoint and $BP_{\nu}=B$. Moreover, $B$ maps $H$ into $T_{p}$, so
$\langle\nu,Bz\xi\rangle=0,$ for all $\xi\in\Xi$, that is, $(Bz)^{\ast}\nu=0$.
Therefore (\ref{eq:BCsmooth}) applies to $Bz$ and it produces:%
\begin{equation}
\left\langle \nu,f(t,p,Bz)\right\rangle \leq\frac{1}{2}\operatorname{Tr}%
\left(  S_{p}(Bz)(Bz)^{\ast}\right)  . \label{a}%
\end{equation}

For the curvature term, since $I+dS_{p}$ is invertible and $B=\left(
I+dS_{p}\right)  ^{-1}P_{\nu},$ we have%
\[
\left(  I+dS_{p}\right)  B=\left(  I+dS_{p}\right)  \left(  I+dS_{p}\right)
^{-1}P_{\nu}=P_{\nu}.
\]
Expanding the left hand side, $(I+dS_{p})B=B+dS_{p}B$, hence $dS_{p}B=P_{\nu
}-B$. Next, $P_{\nu}$ is an orthogonal projection, so $P_{\nu}^{2}=P_{\nu}$
and, therefore, $BP_{\nu}=\left(  I+dS_{p}\right)  ^{-1}P_{\nu}P_{\nu}=\left(
I+dS_{p}\right)  ^{-1}P_{\nu}=B.$ Multiplying the identity $dS_{p}B=P_{\nu}-B$
on the left by $B$, we obtain%
\[
d\,BS_{p}B=BP_{\nu}-B^{2}=B-B^{2}=B(I-B).
\]
Since $B$ is self-adjoint and $zz^{\ast}$ is of trace class, the cyclicity of
the trace gives
\begin{equation}
2d\frac{1}{2}\operatorname{Tr}\left(  S_{p}(Bz)(Bz)^{\ast}\right)
=d\,\operatorname{Tr}\left(  BS_{p}B\,zz^{\ast}\right)  =\operatorname{Tr}%
\left(  B(I-B)zz^{\ast}\right)  . \label{b}%
\end{equation}

With the assumptions on $f$,%
\[
\left\vert f(t,y,z)-f(t,p,Bz)\right\vert \leq L\left(  |y-p|+|z-Bz|\right)
=L\left(  d+\left\vert (I-B)z\right\vert \right)  .
\]
Since $\left\vert \nu\right\vert =1$, using (\ref{a}), (\ref{b}) and
$2dL\left\vert (I-B)z\right\vert \leq L^{2}d^{2}+\left\vert (I-B)z\right\vert
^{2},$ we obtain%
\[%
\begin{array}
[c]{ccl}%
2d\langle\nu,f(t,y,z)\rangle & \leq & 2d\left\langle \nu
,f(t,p,Bz)\right\rangle +2Ld^{2}+2dL\left\vert (I-B)z\right\vert \medskip\\
& \leq & \operatorname{Tr}\left(  B(I-B)zz^{\ast}\right)  +\left\vert
(I-B)z\right\vert ^{2}+(2L+L^{2})d^{2}.
\end{array}
\]
In conclusion, since $I-B$ is self-adjoint,
\[
\left\vert (I-B)z\right\vert ^{2}=\operatorname{Tr}\left(  (I-B)zz^{\ast
}(I-B)\right)  =\operatorname{Tr}\left(  (I-B)^{2}zz^{\ast}\right)  ,
\]
and Lemma \ref{lem:smoothPi} gives%
\[
\operatorname{Tr}\left(  B(I-B)zz^{\ast}\right)  +\left\vert (I-B)z\right\vert
^{2}=\operatorname{Tr}\left(  (I-B)zz^{\ast}\right)  =\Gamma_{K}(y,z).
\]
Consequently,%
\[
2\left\langle y-\Pi_{K}y,f(t,y,z)\right\rangle \leq\Gamma_{K}(y,z)+(2L+L^{2}%
)d_{K}^{2}(y),
\]
which is (\ref{eq:b}), with $C=2L+L^{2}$. Theorem \ref{thm:main} shows that
$K$ is viable.\hfill
\end{proof}

\begin{remark}
The constant $2L+L^{2}$ is the same as in the necessity part of Theorem
\ref{thm:main}, and no curvature bound enters the constant, neither from below
(flat points) nor from above. The only inequality used is $2Ld\,\left\vert
(I-B)z\right\vert \leq\left\vert (I-B)z\right\vert ^{2}+L^{2}d^{2}$, i.e. the
defect between the curvature at $p$ and the curvature seen from $y$ is exactly
$\left\vert (I-B)z\right\vert ^{2}$, which absorbs the Lipschitz error. In
particular, for convex sets with $C^{2}$ boundary in $\mathbb{R}^{m}$, the
second-order condition of Buckdahn, Quincampoix and R\u{a}\c{s}canu
\cite{Buckdahn/Quincampoix/Rascanu:00} reduces to a condition on $\partial K$ only.
\end{remark}

\section{Particular convex sets and Applications\label{sets and app}}

\subsection{Balls of a Hilbert space\label{sec:ball}}

\begin{corollary}
Let Assumptions (\ref{Assumptions on f}-$(\mathrm{D})$) hold and let
$K=\bar{B}_{R}(a)\subset H$ be the closed ball of center $a$ and radius $R$.
For $p\in\partial K$ let $\nu_{p}=(p-a)/R$. Then $K$ is viable if and only if
\[
\left\langle \nu_{p},f(t,p,z)\right\rangle \leq\frac{|z|^{2}}{2R}%
,\quad\text{for all }t,\ p\in\partial K,\ z\in L_{2}(\Xi,H),\text{ with
}z^{\ast}\nu_{p}=0.
\]

\end{corollary}

\begin{proof}
Here%
\[
b(y)=|y-a|-R,
\]
which is of class $C^{\infty}$ on $\{y\neq a\}$, with $Db(y)=\nu$ and
$D^{2}b(y)=|y-a|^{-1}P_{\nu}$, where $\nu=(y-a)/|y-a|$. Choose $r$ with
$2r<R$. On the tube $\{\left\vert b\right\vert <2r\}$ we have $\left\vert
y-a\right\vert >R-2r>0$, so $D^{2}b$ is bounded by $(R-2r)^{-1}$ and uniformly
continuous there. Hence Condition \ref{ass:smooth} holds, and $S_{p}%
=R^{-1}P_{\nu_{p}}$. If $z^{\ast}\nu_{p}=0$, then $(\nu_{p}\otimes\nu_{p}%
)z=0$, so $P_{\nu_{p}}z=z$ and we get%
\[
\frac{1}{2}\operatorname{Tr}(S_{p}zz^{\ast})=\frac{1}{2R}|P_{\nu_{p}}%
z|^{2}=\frac{|z|^{2}}{2R}.
\]
Theorem~\ref{thm:smooth} gives the claim. Observe that the whole
Hilbert--Schmidt norm of $z$ enters: the curvature of the boundary sphere acts
in all tangential directions at once.\hfill
\end{proof}

\subsection{The positive cone of $L^{2}$\label{sec:cone}}

Let $H=L^{2}(\Theta,\mu)$ for a $\sigma$-finite measure space $(\Theta,\mu)$
and $K=L_{+}^{2}$. Unless indicated otherwise, integrals are over $\Theta$
with respect to $\mu\left(  dx\right)  \equiv d\mu$ and $\{y<0\}$ stands for
$\{x\in\Theta:y\left(  x\right)  <0\}.$ Then, by denoting the positive part of
the function $y\in H$ by $y^{+}\left(  x\right)  =\max\{y\left(  x\right)
,0\}$,%
\[
\Pi_{K}y=y^{+},\quad\varphi(y):=d_{K}^{2}(y)=\int_{\Theta}(y^{-})^{2}%
\mu\left(  dx\right)  ,\quad D\varphi(y)=2(y-y^{+})=-2y^{-}.
\]
For $p\in L_{+}^{2}$, denote%
\[
\left\{
\begin{array}
[c]{l}%
N_{K}(p)=\{\nu\in L^{2}:\nu\leq0,\ \nu=0\text{ a.e. on }\{p>0\}\},\medskip\\
T_{K}(p)=\{h\in L^{2}:h\geq0\text{ a.e. on }\{p=0\}\},
\end{array}
\right.
\]
so that
\[
\mathrm{lin}\,T_{K}(p)=\{h\in L^{2}:h=0\text{ a.e. on }\{p=0\}\}.
\]
We now identify $L_{2}(\Xi,L^{2}(\Theta,\mu))\cong L^{2}(\Theta,\mu,\Xi)$, as
follows. For $z\in L_{2}(\Xi,L^{2}(\Theta,\mu))$ there is a measurable map
$x\mapsto z(x)\in\Xi$, unique up to $\mu$-null sets, such that%
\[
(z\xi)(x)=\langle z(x),\xi\rangle,\quad\text{for }\mu\text{-a.e. }x,\text{ for
every }\xi\in\Xi,\quad\text{and}\quad|z|_{L_{2}(\Xi,H)}^{2}=\int_{\Theta
}|z(x)|_{\Xi}^{2}\,\mu(dx).
\]
Conversely, every $\zeta\in L^{2}(\Theta,\mu,\Xi)$ defines $z\in L_{2}(\Xi,H)$
by $(z\xi)(x)=\langle\zeta(x),\xi\rangle$, with $z(x)=\zeta(x)$ a.e. The map
$z\mapsto z(\cdot)$ is therefore an isometric isomorphism of $L_{2}(\Xi,H)$
onto $L^{2}(\Theta,\mu,\Xi)$, and it does not depend on the choice of the
orthonormal basis $(e_{k})_{k\geq1}$ of $\Xi$.

The construction of $z$ is done as follows. For each $k$, $ze_{k}\in
L^{2}(\Theta,\mu)$. Fix a representative of each $ze_{k}$. By Tonelli's
theorem,%
\[
\int_{\Theta}\sum_{k\geq1}\left(  (ze_{k})(x)\right)  ^{2}\mu(dx)=\sum
_{k\geq1}\Vert ze_{k}\Vert_{L^{2}}^{2}=|z|_{L_{2}(\Xi,H)}^{2}<\infty.
\]
Hence $\sum_{k}((ze_{k})(x))^{2}<\infty$ for $\mu$-a.e. $x$, and for such $x$
we set
\[
z(x)=\sum_{k\geq1}(ze_{k})(x)\,e_{k}\in\Xi,
\]
and $z(x)=0$ on the remaining null set. The map $x\mapsto z(x)$ is measurable,
as the pointwise limit of the measurable finite sums $\sum_{k\leq N}%
(ze_{k})(x)e_{k}$. By Parseval, $|z(x)|_{\Xi}^{2}=\sum_{k}((ze_{k})(x))^{2}.$
Then
\[
(zg)(x)=\sum_{k\geq1}g_{k}\langle z(x),e_{k}\rangle_{\Xi}=\sum_{k\geq1}%
g_{k}\left(  ze_{k}\right)  \left(  x\right)
\]
is, for a.e. $x$, a centred real Gaussian variable with variance $|z(x)|^{2}$.
In particular, by symmetry,
\begin{equation}
\mathbb{E}_{\gamma}\left[  \left(  \left(  zg\right)  (x)^{-}\right)
^{2}\right]  =\frac{1}{2}\mathbb{E}_{\gamma}\left[  (zg)(x)^{2}\right]
=\frac{1}{2}\left\vert z(x)\right\vert ^{2}. \label{eq:halfgauss}%
\end{equation}
We first compute $\Gamma_{K}$.

\begin{lemma}
\label{lem:coneGamma} For $y\in H=L^{2}(\Theta,\mu)$ and $z\in L_{2}(\Xi,H)$,
\begin{equation}
\Gamma_{K}(y,z)=\lim_{h\searrow0}Q_{h}(y,z)=\int_{\{y<0\}}\left\vert
z(x)\right\vert ^{2}d\mu+\frac{1}{2}\int_{\{y=0\}}\left\vert z(x)\right\vert
^{2}d\mu. \label{stated gamma}%
\end{equation}

\end{lemma}

\begin{proof}
Consider the function $\theta:\mathbb{R\rightarrow R}_{+},$ $\theta
(r)=(r^{-})^{2}$. Then $\theta$ is convex and of class $C^{1}$, with
$\theta^{\prime}(r)=-2r^{-}$ and $\theta^{\prime\prime}=2~\mathbf{1}%
_{\{r<0\}}\leq2$ a.e. Since $\varphi(y)=\int\theta(y)d\mu$ and $D\varphi
(y)=\theta^{\prime}(y)$, we have%
\[
R(y,y+k)=\int\left(  \theta(y+k)-\theta(y)-\theta^{\prime}(y)k\right)  d\mu.
\]
The integrand is nonnegative, by convexity, and at most $k(x)^{2}$, since
$\theta^{\prime\prime}\leq2$. Pointwise in $x$, the integrand becomes:

\begin{itemize}
\item Where $y(x)<0$, it equals $(y+k)^{2}-y^{2}-2yk=k(x)^{2},$ as soon as
$\left\vert k(x)\right\vert \leq\left\vert y(x)\right\vert $.

\item Where $y(x)=0$, it equals $\theta(k(x))=(k(x)^{-})^{2}$.

\item Where $y(x)>0$, it equals $((y+k)^{-})^{2}$, which vanishes unless
$\left\vert k(x)\right\vert >y(x)$, and is then at most $k(x)^{2}$.
\end{itemize}

Since $\mathbb{E}_{\gamma}\left[  \left\langle D\varphi(y),zg\right\rangle
\right]  =0$, we have $Q_{h}(y,z)=h^{-1}\mathbb{E}_{\gamma}R(y,y+\sqrt
{h}\,zg)$. Take $k=\sqrt{h}\,zg$ and split the integral over the three sets
discussed above. All integrands are nonnegative, so Fubini's theorem allows us
to exchange $\mathbb{E}_{\gamma}$ and $\int d\mu$. We obtain:

\begin{itemize}
\item \textit{On }$\{y=0\}:$ The contribution to $Q_{h}$ is exactly, according
to (\ref{eq:halfgauss}),%
\[
\mathbb{E}_{\gamma}\int_{\{y=0\}}((zg)(x)^{-})^{2}d\mu=\frac{1}{2}%
\int_{\{y=0\}}\left\vert z(x)\right\vert ^{2}d\mu
\]
and it does not depend on $h$.

\item \textit{On }$\{y<0\}:$ For fixed $x$ and $g$, $\sqrt{h}\left\vert
(zg)(x)\right\vert \leq\left\vert y(x)\right\vert ,$ for $h$ small. By Fatou's
lemma in $x$ and in $g$, the lower limit of the contribution is at least%
\[
\mathbb{E}_{\gamma}\int_{\{y<0\}}(zg)(x)^{2}d\mu=\int_{\{y<0\}}\left\vert
z(x)\right\vert ^{2}d\mu.
\]
Since the integrand is at most $k(x)^{2}$, the contribution is also at most
$\int_{\{y<0\}}|z(x)|^{2}d\mu,$ for every $h$. Hence it converges to
$\int_{\{y<0\}}|z(x)|^{2}d\mu$.

\item \textit{On }$\{y>0\}:$ The contribution is at most
\[
\mathbb{E}_{\gamma}\int_{\{y>0\}}(zg)(x)^{2}\mathbf{1}_{\{\sqrt{h}\left\vert
(zg)(x)\right\vert >y(x)\}}d\mu.
\]
The integrand is dominated by $(zg)(x)^{2}$, which is integrable for
$\mu\otimes\gamma$, and tends to $0$ pointwise since $y(x)>0$. By dominated
convergence the contribution tends to $0$.
\end{itemize}

Summing up, $Q_{h}(y,z)$ converges as $h\searrow0$, and its limit, which
equals the lower limit $\Gamma_{K}(y,z)$, is the stated expression
(\ref{stated gamma}). Remark that the weight $1/2$ on $\{y=0\}$ is the
Gaussian average \eqref{eq:halfgauss}: at a point where $y(x)=0$, only the
negative half of the noise leaves the cone. The proof is now complete.\hfill
\end{proof}

\begin{proposition}
\label{prop:cone} Let Assumptions (\ref{Assumptions on f}-$(\mathrm{D})$)
hold, for an arbitrary driver $f$. Then $L_{+}^{2}$ is viable if and only if,
for all $t\in\lbrack0,T]$,
\begin{equation}
f(t,p,z)\geq0\text{ a.e. on }\{p=0\},\quad\text{for all }p\in L_{+}^{2}\text{
and all }z\text{ with }z=0\text{ a.e. on }\{p=0\}. \label{eq:BCcone}%
\end{equation}

\end{proposition}

\begin{proof}
\textit{Necessity.} Let $K=L_{+}^{2}$ be viable, $p\in L_{+}^{2}$ and $z\in
L_{2}(\Xi,H)$ with $z(x)=0$ for $\mu$-a.e. $x\in\{p=0\}$. Then $(zg)(x)=0,$
for a.e. $x\in\{p=0\}$, $\gamma$-a.s.$\smallskip$

We first prove that\emph{ }$z\in\mathcal{T}_{K}^{2}(p),$ that is
$\mathbb{E}_{\gamma}\left[  d_{K}^{2}(p+s\,zg)\right]  =o(s^{2})$ as
$s\searrow0$. Indeed, for $s>0$, $p+s\,zg\in L^{2}(\Theta,\mu)$, $\gamma
$-a.s., and since $\Pi_{K}y=y^{+}$,%
\[
d_{K}^{2}(p+s\,zg)=\Vert(p+s\,zg)^{-}\Vert_{L^{2}}^{2}=\int_{\Theta}\left(
(p(x)+s\,(zg)(x))^{-}\right)  ^{2}\mu(dx).
\]
We now consider the integrand on $\{p=0\}$, and on $\{p>0\}.$ For a.e.
$x\in\{p=0\}$ we have $z(x)=0$, hence $(zg)(x)=\sum_{k\geq1}g_{k}\left\langle
z(x),e_{k}\right\rangle _{\Xi}=0$, $\gamma$-a.s. Fix $x$ and $g$, and let us
denote $a:=p(x)\geq0$ and $b:=(zg)(x)\in\mathbb{R}$.

\begin{itemize}
\item If $a=0$, then $b=0$, so $((a+sb)^{-})^{2}=0$.

\item If $a>0$ and $s\left\vert b\right\vert \leq a$, then $a+sb\geq
a-s\left\vert b\right\vert \geq0$, so $((a+sb)^{-})^{2}=0$.

\item If $a>0$ and $s\left\vert b\right\vert >a$, then $(a+sb)^{-}%
=\max\{-a-sb,0\}\leq\max\{-sb,0\}\leq s\left\vert b\right\vert $, since $a>0$.
Hence $((a+sb)^{-})^{2}\leq s^{2}b^{2}$.
\end{itemize}

Consequently, in all cases,%
\[
\left(  \left(  p(x)+s\,\left(  zg\right)  (x)\right)  ^{-}\right)  ^{2}\leq
s^{2}\,(zg)(x)^{2}\,\mathbf{1}_{\{0<p\left(  x\right)  <s\left\vert
(zg)(x)\right\vert \}}.
\]
Integrating over $\Theta$ and dividing by $s^{2}$, we obtain%
\[
s^{-2}d_{K}^{2}\left(  p+s\,zg\right)  \leq J_{s}(g):=\int_{\Theta}%
(zg)(x)^{2}\,\mathbf{1}_{\{0<p(x)<s|(zg)(x)|\}}\,\mu(dx).
\]
Consider $J_{s}$ as an integral over $\Theta\times\mathbb{R}^{\mathbb{N}},$
with respect to the product measure $\mu\otimes\gamma$. The integrand of the
above integral is at most $(zg)(x)^{2}$, and by Fubini's theorem
\[
\mathbb{E}_{\gamma}\left[  \int_{\Theta}(zg)(x)^{2}\mu(dx)\right]
=\int_{\Theta}\mathbb{E}_{\gamma}\left[  (zg)(x)^{2}\right]  \mu
(dx)=\int_{\Theta}\left\vert z(x)\right\vert _{\Xi}^{2}\mu(dx)=\left\vert
z\right\vert _{L_{2}(\Xi,H)}^{2}<\infty,
\]
since $(zg)(x)$ is a centred Gaussian variable with variance $\left\vert
z(x)\right\vert _{\Xi}^{2}$. By the dominated convergence on $\Theta
\times\mathbb{R}^{\mathbb{N}}$, $\mathbb{E}_{\gamma}\left[  J_{s}\right]
\rightarrow0$ as $s\searrow0$. Since $J_{s}\geq0$, this is the convergence
$J_{s}\rightarrow0$ in $L^{1}(\gamma)$. Consequently,%
\[
s^{-2}\,\mathbb{E}_{\gamma}\left[  d_{K}^{2}(p+s\,zg)\right]  \leq
\mathbb{E}_{\gamma}\left[  J_{s}\right]  \rightarrow0,
\]
that is,%
\begin{equation}
\mathbb{E}_{\gamma}\left[  d_{K}^{2}(p+s\,zg)\right]  =o(s^{2}),\quad
\text{and}\quad z\in\mathcal{T}_{K}^{2}(p). \label{z in TK}%
\end{equation}

We also have, $\kappa_{K}(p,\nu,z)=0,$\textit{ }for all\textit{ }$\nu\in
N_{K}(p)$\textit{.} Let $\nu\in N_{K}(p)$, so that $\nu\leq0$ and $\nu=0$ a.e.
on $\{p>0\}$. For $s>0$, since $\Pi_{K}(p+s\,zg)=(p+s\,zg)^{+}$, we obtain (if
no confusion, the integrals are written in a shorter form)%
\[
\left\langle \nu,p-\Pi_{K}(p+s\,zg)\right\rangle _{H}=\int_{\{p>0\}}%
\nu\,\left(  p-\left(  p+s\,zg\right)  ^{+}\right)  d\mu+\int_{\{p=0\}}%
\nu\,\left(  p-\left(  p+s\,zg\right)  ^{+}\right)  d\mu.
\]
The first integral vanishes because $\nu=0$ a.e. on $\{p>0\}$. For the second
integral, on $\{p=0\}$ we have $(zg)(x)=0$ for a.e. $x$, $\gamma$-a.s., so
$p-(p+s\,zg)^{+}=-(s\,zg)^{+}=0$ a.e. there, and the second integral vanishes.
Hence%
\[
\left\langle \nu,p-\Pi_{K}(p+s\,zg)\right\rangle _{H}=0,\quad\text{for
every}\quad s>0,\quad\gamma-a.s.,\quad\text{and}\quad\kappa_{K}(p,\nu,z)=0.
\]
According to (\ref{z in TK}) from the first part, $z\in\mathcal{T}_{K}^{2}%
(p)$. Therefore, one can apply Theorem \ref{thm:B} and we obtain, for every
$t\in(0,T]$ and every $\nu\in N_{K}(p)$,%
\[
\int_{\Theta}\nu\,f(t,p,z)d\mu=\left\langle \nu,f(t,p,z)\right\rangle _{H}%
\leq\kappa_{K}(p,\nu,z)=0.
\]

Fix now $t\in(0,T]$ and set $u=f(t,p,z)\in L^{2}(\Theta,\mu)$. Since $\mu$ is
$\sigma$-finite, there exists a decomposition $\Theta=\bigcup_{n\geq1}%
\Theta_{n},$ with $\mu(\Theta_{n})<\infty$. For each $n$, let
\[
A_{n}:=\{p=0\}\cap\{u<0\}\cap\Theta_{n},\quad\text{and set}\quad\nu
_{n}:=-\mathbf{1}_{A_{n}}.
\]
Clearly, $\nu_{n}\in L^{2},$ because $\mu(A_{n})<\infty$, $\nu_{n}\leq0$, and
$\nu_{n}=0$ on $\{p>0\}$, so $\nu_{n}\in N_{K}(p)$. The inequality above gives%
\[
0\geq\int_{\Theta}\nu_{n}u\,d\mu=-\int_{A_{n}}u\,d\mu=\int_{A_{n}}|u|\,d\mu,
\]
since $u<0$ on $A_{n}$. Hence $\mu(A_{n})=0,$ for every $n$, and therefore
$\mu(\{p=0\}\cap\{u<0\})=0$, that is, $f(t,p,z)\geq0,$ a.e. on $\{p=0\}$%
.$\smallskip$

By the continuity with respect to $t$ in Assumption~(\ref{Assumptions on f}%
-$(\mathrm{D})$), $f(t,p,z)\rightarrow f(0,p,z),$ in $L^{2}(\Theta,\mu)$ as
$t\searrow0$ and, consequently, there exists a subsequence converging $\mu
$-a.e., and a.e. nonnegativity on $\{p=0\}$ passes to such limits. Therefore,%
\[
f(0,p,z)\geq0\quad\quad\text{a.e. on}\quad\quad\{p=0\},
\]
which is exactly (\ref{eq:BCcone}).\medskip

Before proving sufficiency, note that, by the above, every $z$ vanishing a.e.
on $\{p=0\}$ belongs to $\mathcal{T}_{K}^{2}(p)$. Conversely, by Lemma
\ref{lem:T2}, every $z\in\mathcal{T}_{K}^{2}(p)$ satisfies%
\[
\mathrm{Range}\,z\subset\mathrm{lin}\,T_{K}(p)=\{h:h=0\text{ a.e. on
}\{p=0\}\},
\]
which means that $(z\xi)(x)=\langle z(x),\xi\rangle_{\Xi}=0,$ for a.e.
$x\in\{p=0\}$ and every $\xi$. This implies $z(x)=0$ a.e. on $\{p=0\}$. Hence
the $z$ in (\ref{eq:BCcone}) are exactly the admissible ones in Theorem
\ref{thm:B}, and the necessary condition of Theorem \ref{thm:B} cannot give
more than (\ref{eq:BCcone}).\medskip

\textit{Sufficiency.} Assume now that (\ref{eq:BCcone}) takes place. We want
to verify the condition (\ref{eq:b}) of Theorem \ref{thm:main}.

For $y\in L_{+}^{2}$ it is trivial, since its left side vanishes and
$\Gamma_{K}\geq0$. Now let $y\notin L_{+}^{2}$ and $p:=y^{+}$, so that%
\[
\{p=0\}=\{y\leq0\},\quad y-p=-y^{-}\quad\quad\text{and}\quad\quad
d_{K}(y)=\Vert y^{-}\Vert.
\]
Let $z^{\prime}:=z\mathbf{1}_{\{y>0\}}$, which vanishes on $\{p=0\}$.
According to the assumption (\ref{eq:BCcone}), $f(t,p,z^{\prime})\geq0$ a.e.
on $\{y\leq0\}$, which contains the support of $y^{-}$. Let us denote%
\[
a^{2}:=\int_{\{y\leq0\}}\left\vert z(x)\right\vert ^{2}d\mu=|z-z^{\prime}%
|^{2}.
\]
Then, using the Lipschitz property of $f$ and the equality $\Vert
y-p\Vert=\Vert y^{-}\Vert$, we deduce, by Young's inequality,%
\[%
\begin{array}
[c]{ccl}%
2\left\langle y-y^{+},f(t,y,z)\right\rangle  & = & -2%
%TCIMACRO{\dint }%
%BeginExpansion
{\displaystyle\int}
%EndExpansion
y^{-}f\left(  t,p,z^{\prime}\right)  \,d\mu-2%
%TCIMACRO{\dint }%
%BeginExpansion
{\displaystyle\int}
%EndExpansion
y^{-}\left(  f\left(  t,y,z\right)  -f\left(  t,p,z^{\prime}\right)  \right)
d\mu\medskip\\
& \leq & 0+2L\left\vert \left\vert y^{-}\right\vert \right\vert \,\left(
\left\vert \left\vert y-p\right\vert \right\vert +\left\vert z-z^{\prime
}\right\vert \right)  =2L\left\vert \left\vert y^{-}\right\vert \right\vert
\left(  \left\vert \left\vert y^{-}\right\vert \right\vert +a\right)
\medskip\\
& \leq & 2\left(  L+L^{2}\right)  \left\vert \left\vert y^{-}\right\vert
\right\vert ^{2}+\dfrac{1}{2}a^{2}.
\end{array}
\]
By Lemma \ref{lem:coneGamma}, we have%
\[
\frac{1}{2}a^{2}=\frac{1}{2}\int_{\{y<0\}}\left\vert z(x)\right\vert ^{2}%
d\mu+\frac{1}{2}\int_{\{y=0\}}\left\vert z(x)\right\vert ^{2}d\mu\leq
\Gamma_{K}(y,z).
\]
Consequently,%
\[
2\left\langle y-\Pi_{K}y,f(t,y,z)\right\rangle \leq\Gamma_{K}(y,z)+(2L+2L^{2}%
)d_{K}^{2}(y),
\]
which is exactly (\ref{eq:b}), with $C=2L+2L^{2}$. Theorem \ref{thm:main}
shows that $L_{+}^{2}$ is viable and the proof is now complete.\hfill
\end{proof}

\begin{corollary}
\label{cor:conelocal} Let $f(t,y,z)(x)=F(t,x,y(x),z(x))$ be a local driver,
with $F$ measurable, Lipschitz in $(r,\zeta)$ uniformly in $(t,x)$, and such
that $f$ satisfies Assumptions (\ref{Assumptions on f}-$(\mathrm{D})$). Then
$L_{+}^{2}$ is viable if and only if $F(t,x,0,0)\geq0,$ for all $t$ and a.e.
$x$.
\end{corollary}

\begin{proof}
If $p\in L_{+}^{2}$ and $z=0$ a.e. on $\{p=0\}$, then $f(t,p,z)(x)=F(t,x,0,0)$
for a.e. $x\in\{p=0\}$. So (\ref{eq:BCcone}) reduces to $F(t,\cdot,0,0)\geq0,$
a.e. on $\{p=0\},$ for all $p\in L_{+}^{2}$. Taking $p=0$, for which
$\{p=0\}=\Theta$, this is equivalent to $F(t,\cdot,0,0)\geq0$ a.e. on $\Theta
$.\hfill
\end{proof}

\begin{remark}
The positive cone $L_{+}^{2}$ has empty interior when $\mu$ is not purely
atomic with finitely many atoms, and it is not smooth: at every boundary point
it has \textquotedblleft corners\textquotedblright\ in infinitely many
directions. Condition~\ref{ass:smooth} therefore fails. Nevertheless the
boundary condition alone characterizes viability, for arbitrary Lipschitz
drivers and with no uniformity assumption. The mechanism is that of
Theorem~\ref{thm:smooth}: $z^{\prime}$ plays the role of $Bz$, and the defect
$z-z^{\prime}$ is absorbed by $\Gamma_{K}$, through the weight $1/2$ on
$\{y=0\}$ produced by the Gaussian average. Theorem~\ref{thm:A} does not cover
these results when $f$ depends on $z$.
\end{remark}

\subsection{Application: comparison theorems\label{sec:comparison}}

A comparison theorem requires an order. On a general separable Hilbert space
$H_{0}$ there is no canonical one. Therefore, we fix a closed convex cone
$C\subset H_{0}$, with the induced order given by
\[
y^{1}\geq_{C}y^{2}\quad\quad\text{if}\quad\quad y^{1}-y^{2}\in C.
\]
Examples are the positive cone of $L^{2}(\Theta,\mu)$ and Lorentz cones
$\{y:\left\langle y,e\right\rangle \geq\alpha\left\vert P_{e}y\right\vert \}$.
We derive a comparison result starting from the viability of $\{y^{1}-y^{2}\in
C\}$, using the following elementary invariance.

\subsubsection{General cones}

\begin{lemma}
[Linear isometries]\label{lem:isometry} Let $U:H\rightarrow H^{\prime}$ be a
linear surjective isometry between two separable Hilbert spaces, and
\[
f^{U}\left(  t,y^{\prime},z^{\prime}\right)  :=Uf\left(  t,U^{-1}y^{\prime
},U^{-1}z^{\prime}\right)  ,\quad\text{where}\quad U^{-1}z^{\prime}%
:=U^{-1}\circ z^{\prime}.
\]
Then $(Y,Z)$ solves (\ref{bsde}), with data $(\xi,f)$ if and only if $(UY,UZ)$
solves it with data $\left(  U\xi,f^{U}\right)  $. In particular $K$ is viable
for $f$ if and only if $UK$ is viable for $f^{U}$, and $f^{U}$ satisfies
Assumptions (\ref{Assumptions on f}-$(\mathrm{D})$), with the same constants
as $f$.
\end{lemma}

\begin{proof}
Apply $U$ to the initial BSDE (\ref{bsde}), written under integral form. The
bounded linear operator commutes with Lebesgue and stochastic integrals,
$U\int_{t}^{\tau}Z\,dW=\int_{t}^{\tau}UZ\,dW$, directly for elementary
integrands and in general, by the It\^{o} isometry for the It\^{o} integral.
Since $\left\vert Uz\right\vert =\left\vert z\right\vert $ in $L_{2}%
(\Xi,H^{\prime})$ and $\left\vert Uy\right\vert =\left\vert y\right\vert $,
the constants are preserved and the conclusion follows.\hfill
\end{proof}

\begin{remark}
$U$ can be interpreted as a "space rotation", for example a base permutation,
a rotation, a passage to new coordinates. The process $Z$ takes values in
$L_{2}\left(  \Xi,H\right)  ,$ so $U\circ Z:\Xi\rightarrow H^{\prime},$ that
is $UZ\in L_{2}\left(  \Xi,H^{\prime}\right)  .$ Conversely, for $z^{\prime
}\in L_{2}\left(  \Xi,H^{\prime}\right)  $, $U^{-1}\circ z^{\prime}\in
L_{2}\left(  \Xi,H\right)  .$ Therefore, the noise $W$ remains in the same
space, $\Xi$, only the state space of $Y$ and the range space of $Z$ change.
\end{remark}

\begin{definition}
Let $f^{1},f^{2}$ be two drivers on $H_{0},$ satisfying Assumptions
(\ref{Assumptions on f}-$(\mathrm{D})$), and let $(Y^{i},Z^{i})_{i=1,2}$ be
the solution with data $(\xi^{i},f^{i})_{i=1,2}$. We say that comparison holds
for $C$ if, for every $\tau\in(0,T]$ and all $\xi^{1},\xi^{2}\in L^{2}%
(\Omega,\mathcal{F}_{\tau},\mathbb{P},H_{0})$ with $\xi^{1}\geq_{C}\xi^{2}$
a.s., we have $Y_{t}^{1}\geq_{C}Y_{t}^{2}$ for all $t\in\lbrack0,\tau]$ a.s.
\end{definition}

We present the following comparison result.

\begin{theorem}
\label{thm:compgeneral} Comparison holds for the fixed closed convex cone
$C\subset H_{0}$ if and only if there exists a constant $\bar{c}_{0}\geq0$
such that, for all $t$, $y^{1},y^{2}\in H_{0}$ and $z^{1},z^{2}\in L_{2}%
(\Xi,H_{0})$, with $\Delta y:=y^{1}-y^{2}$ and $\Delta z:=z^{1}-z^{2}$,
\begin{equation}
2\left\langle \Delta y-\Pi_{C}\Delta y,f^{1}(t,y^{1},z^{1})-f^{2}%
(t,y^{2},z^{2})\right\rangle \leq\Gamma_{C}(\Delta y,\Delta z)+\bar{c}%
_{0}d_{C}^{2}(\Delta y). \label{eq:compgeneral}%
\end{equation}

\end{theorem}

\begin{proof}
Consider the product space $H=H_{0}\times H_{0}$, with $\left\vert \left(
y^{1},y^{2}\right)  \right\vert ^{2}=\left\vert y^{1}\right\vert
^{2}+\left\vert y^{2}\right\vert ^{2}$. An operator $z\in L_{2}(\Xi,H)$ is a
pair $(z^{1},z^{2})$ with $z^{i}\in L_{2}(\Xi,H_{0}),$ $i=1,2$, $z\xi=\left(
z^{1}\xi,z^{2}\xi\right)  $ and $|z|^{2}=\left\vert z^{1}\right\vert
^{2}+\left\vert z^{2}\right\vert ^{2}$. Define the combined drift%
\[
F\left(  t,\left(  y^{1},y^{2}\right)  ,(z^{1},z^{2})\right)  :=\left(
f^{1}\left(  t,y^{1},z^{1}\right)  ,f^{2}\left(  t,y^{2},z^{2}\right)
\right)  .
\]
By Minkowski's inequality,%
\begin{align*}
\left\vert F(t,y,z)-F\left(  t,\bar{y},\bar{z}\right)  \right\vert  &  \leq
L\left(  \left(  \sum_{i}\left\vert y^{i}-\bar{y}^{i}\right\vert ^{2}\right)
^{1/2}+\left(  \sum_{i}\left\vert z^{i}-\bar{z}^{i}\right\vert ^{2}\right)
^{1/2}\right) \\
&  =L\left(  \left\vert y-\bar{y}\right\vert +\left\vert z-\bar{z}\right\vert
\right)  ,
\end{align*}
and, similarly,%
\[
\left\vert F(t,y,z)-F(s,y,z)\right\vert \leq\sqrt{2}\,\omega\left(  \left\vert
t-s\right\vert \right)  \left(  1+\left\vert y\right\vert +\left\vert
z\right\vert \right)  .
\]
So $F$ satisfies Assumptions (\ref{Assumptions on f}-$(\mathrm{D})$), with the
same Lipschitz constant $L$ and the modulus $\sqrt{2}\,\omega$. If
$(Y^{i},Z^{i})$ is the solution with data $(\xi^{i},f^{i})$, for $i=1,2$, then
$\left(  \left(  Y^{1},Y^{2}\right)  ,\left(  Z^{1},Z^{2}\right)  \right)  $
is the solution with the combined data $\left(  \left(  \xi^{1},\xi
^{2}\right)  ,F\right)  $, by uniqueness.$\smallskip$

To express comparison as viability, let $K=\{\left(  y^{1},y^{2}\right)  \in
H:y^{1}-y^{2}\in C\}$ a nonempty closed convex set. By definition, $\xi
^{1}\geq_{C}\xi^{2}$ means $(\xi^{1},\xi^{2})\in K$, and $Y_{t}^{1}\geq
_{C}Y_{t}^{2}$ means $(Y_{t}^{1},Y_{t}^{2})\in K$. Hence, comparison holds for
$C$ if and only if $K$ is viable for $F$.$\smallskip$

We now make a suitable change of variable. Consider the linear surjective
isometry $U$ of $H$ and its inverse $U^{-1}:$%
\[
U(y^{1},y^{2}):=\left(  \frac{y^{1}-y^{2}}{\sqrt{2}},\frac{y^{1}+y^{2}}%
{\sqrt{2}}\right)  \quad\text{and}\quad U^{-1}(p,v)=\left(  \frac{v+p}%
{\sqrt{2}},\frac{v-p}{\sqrt{2}}\right)
\]
Since $C$ is a cone, $x\in C$ if and only if $x/\sqrt{2}\in C$, so $UK=C\times
H_{0}$. According to Lemma \ref{lem:isometry}, comparison holds for $C$ if and
only if $UK=C\times H_{0}$ is viable for $F^{U}$, and $F^{U}$ satisfies
Assumptions (\ref{Assumptions on f}-$(\mathrm{D})$) with the same constants as
$F$.$\smallskip$

In order to obtain the transformed driver,\textit{ }let us write
$(p,v)=U\left(  y^{1},y^{2}\right)  $ and $(w,q)=U\left(  z^{1},z^{2}\right)
$, that is,%
\begin{equation}
p:=\frac{\Delta y}{\sqrt{2}},\quad v:=\frac{y^{1}+y^{2}}{\sqrt{2}},\quad
w:=\frac{\Delta z}{\sqrt{2}},\quad q:=\frac{z^{1}+z^{2}}{\sqrt{2}}.
\label{transformations}%
\end{equation}
Since $F^{U}\left(  t,\left(  p,v\right)  ,\left(  w,q\right)  \right)
=UF\left(  t,\left(  y^{1},y^{2}\right)  ,\left(  z^{1},z^{2}\right)  \right)
$, its first component is%
\begin{equation}
F_{1}^{U}\left(  t,(p,v),(w,q)\right)  =\dfrac{1}{\sqrt{2}}\left(
f^{1}\left(  t,y^{1},z^{1}\right)  -f^{2}\left(  t,y^{2},z^{2}\right)
\right)  . \label{eq:FU}%
\end{equation}

Let $\tilde{K}:=C\times H_{0}$. Then $\Pi_{\tilde{K}}(p,v)=(\Pi_{C}p,v)$ and
$d_{\tilde{K}}(p,v)=d_{C}(p)$, so
\[
(p,v)-\Pi_{\tilde{K}}(p,v)=(p-\Pi_{C}p,0).
\]
We now compute the Gaussian correction of $\tilde{K}$. For $(w,q)\in L_{2}%
(\Xi,H),$ we have $(w,q)g=(wg,qg)$, so the first component of $(p,v)+\sqrt
{h}\,(w,q)g$ is $p+\sqrt{h}\,wg$. Hence%
\[
\left\{
\begin{array}
[c]{l}%
Q_{h}^{\tilde{K}}((p,v),(w,q))=Q_{h}^{C}(p,w),\quad\text{for every }%
h\text{,}\quad\text{and}\medskip\\
\Gamma_{\tilde{K}}\left(  \left(  p,v\right)  ,\left(  w,q\right)  \right)
=\Gamma_{C}\left(  p,w\right)  .
\end{array}
\right.
\]
According to Theorem \ref{thm:main}, comparison holds if and only if there
exists $\bar{c}_{0}\geq0$ such that, for all $t$, $(p,v)$ and $(w,q)$,%
\begin{equation}
2\left\langle p-\Pi_{C}p,F_{1}^{U}\left(  t,(p,v),(w,q)\right)  \right\rangle
\leq\Gamma_{C}(p,w)+\bar{c}_{0}\,d_{C}^{2}(p), \label{eq:compU}%
\end{equation}
and $\bar{c}_{0}=2L+L^{2}$ can be taken if comparison holds. We now return to
the original variables. Since $C$ is a cone, $\Pi_{C}(\lambda x)=\lambda
\Pi_{C}x$ and $d_{C}(\lambda x)=\lambda d_{C}(x),$ for $\lambda>0$. Hence%
\[
Q_{h}^{C}(\lambda p,\lambda w)=\lambda^{2}Q_{h}^{C}(p,w)\quad\quad
\text{and}\quad\quad\Gamma_{C}(\lambda p,\lambda w)=\lambda^{2}\Gamma
_{C}(p,w).
\]
By (\ref{transformations}), $p=\Delta y/\sqrt{2}$ and $w=\Delta z/\sqrt{2}$,
and (\ref{eq:FU}) gives%
\[
\left\{
\begin{array}
[c]{l}%
2\left\langle p-\Pi_{C}p,F_{1}^{U}\right\rangle =\left\langle \Delta y-\Pi
_{C}\Delta y,f^{1}\left(  t,y^{1},z^{1}\right)  -f^{2}\left(  t,y^{2}%
,z^{2}\right)  \right\rangle ,\medskip\\
\Gamma_{C}(p,w)=\dfrac{1}{2}\Gamma_{C}(\Delta y,\Delta z),\quad\quad
\text{and}\quad\quad d_{C}^{2}(p)=\dfrac{1}{2}d_{C}^{2}(\Delta y).
\end{array}
\right.
\]
Consequently, the inequality (\ref{eq:compU}) becomes%
\[
\left\langle \Delta y-\Pi_{C}\Delta y,f^{1}-f^{2}\right\rangle \leq\frac{1}%
{2}\Gamma_{C}\left(  \Delta y,\Delta z\right)  +\frac{1}{2}\bar{c}_{0}%
\,d_{C}^{2}(\Delta y),
\]
that is, (\ref{eq:compgeneral}) is obtained. Since $U$ is a bijection,
$(p,v,w,q)$ ranges over all of $H\times L_{2}(\Xi,H)$ exactly when
$(y^{1},y^{2},z^{1},z^{2})$ does, so the inequality (\ref{eq:compU}), for all
pairs $(p,v),(w,q)$ is equivalent to the inequality (\ref{eq:compgeneral}),
for all $y^{1},y^{2},z^{1},z^{2}$. The proof of Theorem \ref{thm:compgeneral}
is now complete.\hfill\medskip
\end{proof}

Remark that condition (\ref{eq:compgeneral}) only involves the differences
$\Delta y$, $\Delta z$ and the geometry of $C$ through $\Pi_{C}$ and
$\Gamma_{C}$. To make it explicit one has to compute $\Gamma_{C}$. We do this
for the positive cone of $L^{2}$, where the condition reduces to one on the
coincidence set, as one can see in Subsection \ref{sec:compL2}.

\subsubsection{Comparison in $L^{2}$\label{sec:compL2}}

From now on $H_{0}=L^{2}(\Theta,\mu)$, with $(\Theta,\mu)$ a $\sigma$-finite
measure space such that $H_{0}$ is separable, $C=L_{+}^{2}$, and we identify
$L_{2}(\Xi,H_{0})$ with $L^{2}(\Theta,\mu,\Xi)$. Inequalities between elements
of $H_{0}$ are understood $\mu$-a.e., and \textquotedblleft comparison
holds\textquotedblright\ means comparison for $C=L_{+}^{2}$.

\begin{proposition}
\label{prop:product} Let $G$ be a separable Hilbert space and denote
$H=H_{0}\times G$ and $K=L_{+}^{2}\times G$. Write the elements of $H$ as
$(u,v)$, elements of $L_{2}\left(  \Xi,H\right)  =L_{2}\left(  \Xi
,H_{0}\right)  \times L_{2}\left(  \Xi,G\right)  $ as $(z_{u},z_{v})$ and
$f=(f_{u},f_{v}),$ accordingly. Under Assumptions (\ref{Assumptions on f}%
-$(\mathrm{D})$), $K$ is viable if and only if, for all $t$, $p\in L_{+}^{2}$,
$v\in G$, $z_{v}\in L_{2}(\Xi,G)$ and $z_{u}\in L_{2}(\Xi,H_{0})$ vanishing
a.e. on $\{p=0\}$,
\[
f_{u}\left(  t,(p,v),(z_{u},z_{v})\right)  \geq0,\quad\text{a.e. on }\{p=0\}.
\]

\end{proposition}

\begin{proof}
We have $\Pi_{K}(u,v)=(u^{+},v)$ and $d_{K}^{2}(u,v)=\left\vert \left\vert
u^{-}\right\vert \right\vert ^{2}$, so $K$ only sees the first component. The
first component of $(u,v)+\sqrt{h}\,zg$ is $u+\sqrt{h}\,z_{u}g$, where
$z_{u}g$ is a Gaussian vector of $H_{0}$ with covariance $z_{u}z_{u}^{\ast}$.
Hence $Q_{h}$ and $\Gamma_{K}$ at $((u,v),z)$ coincide with those of
$L_{+}^{2}$ at $(u,z_{u})$, given by Lemma \ref{lem:coneGamma}. Moreover%
\[
N_{K}(p,v)=N_{L_{+}^{2}}(p)\times\{0\}\quad\quad\text{and}\quad\quad
\mathrm{lin}\,T_{K}(p,v)=\mathrm{lin}\,T_{L_{+}^{2}}(p)\times G,
\]
so the admissible $z$ in Theorem \ref{thm:B} are those with $z_{u}=0$ a.e. on
$\{p=0\}$ and $z_{v}$ arbitrary. The proof of Proposition \ref{prop:cone} then
applies, with $z^{\prime}=\left(  z_{u}\mathbf{1}_{\{u>0\}},z_{v}\right)  $ in
the sufficiency part, so that $\left\vert z-z^{\prime}\right\vert ^{2}%
=\int_{\{u\leq0\}}\left\vert z_{u}(x)\right\vert ^{2}d\mu$. The result now
follows.\hfill
\end{proof}

\begin{theorem}
\label{thm:comparison} Comparison holds if and only if, for all $t$, all
$y^{1},y^{2}\in H_{0}$ with $y^{1}\geq y^{2}$, and all $z^{1},z^{2}\in
L^{2}(\Theta,\mu,\Xi)$ with $z^{1}=z^{2}$ a.e. on $A=\{y^{1}=y^{2}\}$, we have%
\begin{equation}
f^{1}\left(  t,y^{1},z^{1}\right)  \geq f^{2}\left(  t,y^{2},z^{2}\right)
\quad\text{a.e. on }A. \label{eq:C}%
\end{equation}

\end{theorem}

\begin{proof}
We follow the proof of Theorem \ref{thm:compgeneral}, with $C=L_{+}^{2}$.
Comparison holds if and only if $L_{+}^{2}\times H_{0}$ is viable for $F^{U}$,
whose first component is given by (\ref{eq:FU}), with%
\[
y^{1}=\frac{v+p}{\sqrt{2}},\quad y^{2}=\frac{v-p}{\sqrt{2}},\quad z^{1}%
=\frac{q+w}{\sqrt{2}},\quad z^{2}=\frac{q-w}{\sqrt{2}}.
\]
We apply Proposition \ref{prop:product} with $G=H_{0}$. Under this bijective
change of variables, the conditions in the first column below become those in
the second column:%
\[
\left\{
\begin{array}
[c]{ccc}%
p\geq0 & \dashrightarrow & y^{1}\geq y^{2},\medskip\\
\{p=0\} & \dashrightarrow & A,\medskip\\
\text{\textquotedblleft}w=0\text{ a.e. on }\{p=0\}\text{\textquotedblright} &
\dashrightarrow & \text{\textquotedblleft}z^{1}=z^{2}\text{ a.e. on
}A\text{\textquotedblright,}\medskip\\
F_{1}^{U}\geq0 & \dashrightarrow & f^{1}\left(  t,y^{1},z^{1}\right)  \geq
f^{2}\left(  t,y^{2},z^{2}\right)  .
\end{array}
\right.
\]
The condition of Proposition~\ref{prop:product} is therefore exactly
(\ref{eq:C}).\hfill
\end{proof}

\begin{corollary}
[Local drivers]\label{cor:complocal} Let, for $i=1,2$, $f^{i}(t,y,z)(x)=F_{i}%
(t,x,y(x),z(x))$, with $F_{i}$ measurable, Lipschitz in $(r,\zeta
)\in\mathbb{R}\times\Xi$ uniformly in $(t,x)$, and such that $f^{i}$ satisfies
Assumptions (\ref{Assumptions on f}-$(\mathrm{D})$). Then comparison holds if
and only if, for every $t$ and $\mu$-a.e. $x$,%
\[
F_{1}(t,x,r,\zeta)\geq F_{2}(t,x,r,\zeta),\quad\text{for all }(r,\zeta
)\in\mathbb{R}\times\Xi.
\]

\end{corollary}

\begin{proof}
\textit{Sufficiency.} Let $y^{1}\geq y^{2}$ and $z^{1}=z^{2}$ a.e. on
$A=\{y^{1}=y^{2}\}$. For a.e. $x\in A$,
\[
F_{1}\left(  t,x,y^{1}(x),z^{1}(x)\right)  \geq F_{2}\left(  t,x,y^{1}%
(x),z^{1}(x)\right)  =F_{2}\left(  t,x,y^{2}(x),z^{2}(x)\right)  ,
\]
which is (\ref{eq:C}).$\smallskip$

\textit{Necessity.} Assume that comparison holds and fix $t$. Let $Q$ be a
countable dense subset of $\mathbb{R}\times\Xi$, which exists since $\Xi$ is
separable, and let $\Theta_{n}\nearrow\Theta$ with $\mu(\Theta_{n})<\infty$,
which exist since $\mu$ is $\sigma$-finite.

Let $(r,\zeta)\in Q$ and $n\geq1$. Take
\[
y^{1}=y^{2}=r\mathbf{1}_{\Theta_{n}}\in L^{2}(\Theta,\mu),\quad\text{and}\quad
z^{1}=z^{2}=\zeta\mathbf{1}_{\Theta_{n}}\in L^{2}(\Theta,\mu,\Xi).
\]
Then $y^{1}\geq y^{2}$, $A=\{y^{1}=y^{2}\}=\Theta$ and $z^{1}=z^{2}$ on $A$.
By Theorem \ref{thm:comparison}, (\ref{eq:C}) holds, and, since $f^{i}%
(t,y^{i},z^{i})(x)=F_{i}(t,x,r,\zeta),$ for $x\in\Theta_{n}$, the set
\[
N_{n,r,\zeta}=\{x\in\Theta_{n}:F_{1}(t,x,r,\zeta)<F_{2}(t,x,r,\zeta)\}
\]
satisfies $\mu(N_{n,r,\zeta})=0$. Consider now%
\[
N:=\bigcup_{n\geq1}\bigcup_{(r,\zeta)\in Q}N_{n,r,\zeta}.
\]
As a countable union of null sets, $\mu(N)=0$. Let $x\in\Theta\setminus N$.
Since $\Theta=\bigcup_{n}\Theta_{n}$, there exists $n$ with $x\in\Theta_{n}$,
and $x\notin N_{n,r,\zeta}$ , for every $(r,\zeta)\in Q$. Hence
\[
F_{1}(t,x,r,\zeta)\geq F_{2}(t,x,r,\zeta),\quad\text{for all }(r,\zeta)\in Q.
\]
Let $x\in\Theta\setminus N$ and $(r,\zeta)\in\mathbb{R}\times\Xi,$ be
arbitrary. Choose $(r_{j},\zeta_{j})\in Q$ with $(r_{j},\zeta_{j}%
)\rightarrow(r,\zeta)$. Since $F_{i}(t,x,\cdot,\cdot)$ is Lipschitz, with a
constant $L_{F}$ independent of $(t,x)$,
\[
\left\vert F_{i}(t,x,r_{j},\zeta_{j})-F_{i}(t,x,r,\zeta)\right\vert \leq
L_{F}\left(  \left\vert r_{j}-r\right\vert +\left\vert \zeta_{j}%
-\zeta\right\vert _{\Xi}\right)  \rightarrow0,\quad\quad i=1,2.
\]
Letting $j\rightarrow\infty$ in $F_{1}(t,x,r_{j},\zeta_{j})\geq F_{2}%
(t,x,r_{j},\zeta_{j})$ gives $F_{1}(t,x,r,\zeta)\geq F_{2}(t,x,r,\zeta)$. In
conclusion, for every $x\in\Theta\setminus N$, with $\mu(N)=0$,%
\[
F_{1}(t,x,r,\zeta)\geq F_{2}(t,x,r,\zeta),\quad\text{for all }(r,\zeta
)\in\mathbb{R}\times\Xi.
\]
The exceptional set $N$ does not depend on $(r,\zeta)$, which is the form of
the condition used in the sufficiency part. The proof is now complete.\hfill
\end{proof}


\bigskip

\bigskip

\bigskip

\begin{thebibliography}{99}                                                                                               %


\bibitem {Barles/Souganidis:91}Barles, G., Souganidis, P. E.,
\textsl{Convergence of approximation schemes for fully nonlinear second order
equations}, Asymptotic Analysis, 4, pp. 271--283, 1991.\vspace{-0.1in}

\bibitem {Buckdahn/Quincampoix/Rascanu:00}Buckdahn, R., Quincampoix, M.,
R\u{a}\c{s}canu, A., \textsl{Viability property for a backward stochastic
differential equation and applications to partial differential equations},
Probability Theory and Related Fields, 116, pp. 485--504, 2000.\vspace{-0.1in}

\bibitem {Buckdahn/Quincampoix/Tessitore:08}Buckdahn, R., Quincampoix, M.,
Tessitore, G., \textsl{Controlled Stochastic Differential Equations under
Constraints in Infinite Dimensional Spaces}, SIAM Journal on Control and
Optimization, Vol. 47, Iss. 1, pp.218-250, 2008.\vspace{-0.1in}

\bibitem {Chassagneux/Elie/Kharroubi:15}Chassagneux, J.-F., Elie, R.,
Kharroubi, I., \textsl{When terminal facelift enforces Delta constraints},
Finance and Stochastics, 19, pp. 329--362, 2015.\vspace{-0.1in}

\bibitem {DaPrato/Frankowska:07}Da Prato, G., Frankowska, H.,
\textsl{Stochastic viability of convex sets}, Journal of Mathematical Analysis
and Applications, 333, pp. 151--163, 2007.\vspace{-0.1in}

\bibitem {DaPrato/Zabczyk:14}Da Prato, G., Zabczyk, J., \textsl{Stochastic
Equations in Infinite Dimensions}, Cambridge University Press, 2$^{nd}$
Edition, 2014.\vspace{-0.1in}

\bibitem {Du/Qiu/Tang:12}Du, K., Qiu, J., Tang, S., \textsl{$L^{p}$ theory for
super-parabolic backward stochastic partial differential equations in the
whole space}, Applied Mathematics and Optimization, 65, pp. 175--219,
2012.\vspace{-0.1in}

\bibitem {Du/Tang:10}Du, K., Tang, S., \textsl{Strong solution of backward
stochastic partial differential equations in $C^{2}$ domains}, Probab. Theory
Relat. Fields, 154: pp.255--285, 2012.\vspace{-0.1in}

\bibitem {Fabbri/Gozzi/Swiech:17}Fabbri, G., Gozzi, F., \'{S}wi\k{e}ch, A.,
\textsl{Stochastic Optimal Control in Infinite Dimension. Dynamic Programming
and HJB Equations}, Springer, 2017.\vspace{-0.1in}

\bibitem {Foote:84}Foote, R. L., \textsl{Regularity of the distance function},
Proceedings of the American Mathematical Society, 92, pp. 153--155,
1984.\vspace{-0.1in}

\bibitem {Fuhrman/Hu/Tessitore:13}Fuhrman, M., Hu, Y., Tessitore, G.,
\textsl{Stochastic maximum principle for optimal control of SPDEs}, Applied
Mathematics and Optimization, 68, pp. 181--217, 2013.\vspace{-0.1in}

\bibitem {Fuhrman/Tessitore:02}Fuhrman, M., Tessitore, G., \textsl{Nonlinear
Kolmogorov equations in infinite dimensional spaces: the backward stochastic
differential equations approach and applications to optimal control}, The
Annals of Probability, 30, pp. 1397--1465, 2002.\vspace{-0.1in}

\bibitem {Goreac:08}Goreac, D., \textsl{Viability of stochastic semi-linear
control systems via the quasi-tangency condition}, IMA Journal of Mathematical
Control and Information, vol. 28, pp. 391--415, 2011.\vspace{-0.1in}

\bibitem {Guatteri/Tessitore:05}Guatteri, G., Tessitore, G., \textsl{On the
backward stochastic Riccati equation in infinite dimensions}, SIAM Journal on
Control and Optimization, 44, pp. 159--194, 2005.\vspace{-0.1in}

\bibitem {Hu/Peng:91}Hu, Y., Peng, S., \textsl{Adapted solution of a backward
semilinear stochastic evolution equation}, Stochastic Analysis and
Applications, 9, pp. 445--459, 1991.\vspace{-0.1in}

\bibitem {Krantz/Parks:81}Krantz, S. G., Parks, H. R., \textsl{Distance to
}$C^{k}$\textsl{\ hypersurfaces}, Journal of Differential Equations, 40, pp.
116--120, 1981.\vspace{-0.1in}

\bibitem {Marinelli/Scarpa:19}Marinelli, C., Scarpa, L., \textsl{On the
positivity of local mild solutions to stochastic evolution equations},
Springer Proceedings in Mathematics \& Statistics, vol 378, pp. 231-245,
2021.\vspace{-0.1in}

\bibitem {Maticiuc/Rascanu:15}Maticiuc, L., R\u{a}\c{s}canu, A.,
\textsl{Backward stochastic variational inequalities on random interval},
Bernoulli, 21, pp. 1166--1199, 2015.\vspace{-0.1in}

\bibitem {Pardoux/Peng:90}Pardoux, E., Peng, S., \textsl{Adapted solution of a
backward stochastic differential equation}, Systems and Control Letters, 14,
pp. 55--61, 1990.\vspace{-0.1in}

\bibitem {Pardoux/Rascanu:14}Pardoux, E., R\u{a}\c{s}canu, A.,
\textsl{Stochastic Differential Equations, Backward SDEs, Partial Differential
Equations}, Springer, 2014.\vspace{-0.1in}

\bibitem {Revuz/Yor:99}Revuz, D., Yor, M., \textsl{Continuous Martingales and
Brownian Motion}, Springer, 3$^{rd}$ Edition, 1999.\vspace{-0.1in}

\bibitem {Tappe:19}Tappe, S., \textsl{Invariance of closed convex cones for
stochastic partial differential equations}, Journal of Mathematical Analysis
and Applications, 451, pp. 1077-1122, 2017.\vspace{-0.1in}

\bibitem {Zhu:10}Zhu, X., \textsl{Backward stochastic viability property with
jumps and applications to the comparison theorem for multidimensional BSDEs
with jumps}, arXiv:1006.1453, 2010.\vspace{-0.1in}
\end{thebibliography}
\end{document}